\documentclass[11pt]{amsart}
\usepackage[T1]{fontenc}
\usepackage[utf8]{inputenc}
\usepackage{lmodern}
\usepackage[margin=1in]{geometry}
\usepackage{amsmath,amssymb,amsthm,mathtools,thmtools}
\usepackage{mathrsfs,tikz-cd}
\usepackage{enumitem,microtype,needspace}
\usepackage[colorlinks=true,linkcolor=blue,citecolor=blue,urlcolor=blue]{hyperref}
\usepackage{cleveref}

\newtheorem{theorem}{Theorem}[section]
\newtheorem{proposition}[theorem]{Proposition}
\newtheorem{lemma}[theorem]{Lemma}
\newtheorem{corollary}[theorem]{Corollary}
\newtheorem{conjecture}[theorem]{Conjecture}

\theoremstyle{definition}
\newtheorem{definition}[theorem]{Definition}

\theoremstyle{remark}
\newtheorem{remark}[theorem]{Remark}
\newtheorem{claim}[theorem]{Claim}
\newtheorem{example}[theorem]{Example}

\newcommand{\Gm}{{\mathbb{G}_m}}
\newcommand{\A}{\mathbb{A}}
\newcommand{\Spec}{\operatorname{Spec}}

\newcommand{\ev}{\operatorname{ev}_1}
\newcommand{\bT}{\mathbb T}
\newcommand{\bQ}{\mathbb Q}
\newcommand{\hU}{\widehat U}
\newcommand{\BT}{\mathcal{B}_\bT}

\newcommand{\PGG}{P_G(\lambda)}
\newcommand{\PGg}{P_G(-\lambda)}

\newcommand{\ZG}{Z_G(\lambda)}
\newcommand{\pr}{\mathrm{pr}}

\newcommand{\cC}{\mathcal C}
\newcommand{\cQ}{\mathcal Q}
\newcommand{\cE}{\mathcal E}
\newcommand{\cO}{\mathcal O}
\newcommand{\cL}{\mathcal L}
\newcommand{\cX}{\mathscr{X}}
\newcommand{\charr}{\mathrm{char}}
\newcommand{\SL}{\mathrm{SL}}
\newcommand{\PGL}{\mathrm{PGL}}
\newcommand{\Pic}{\mathrm{Pic}}
\newcommand{\sst}{\mathrm{ss}}
\newcommand{\STR}{\overline{\mathrm{ST}}_R}

\newcommand{\st}{\mathrm{s}}
\newcommand{\CH}{CH}

\DeclareMathOperator{\Sym}{Sym}
\DeclareMathOperator{\Proj}{Proj}
\DeclareMathOperator{\diag}{diag}

\newcommand{\Isom}{\operatorname{Isom}}
\newcommand{\Aut}{\operatorname{Aut}}
\newcommand{\red}{\operatorname{red}}

\newcommand{\Stab}{\operatorname{Stab}}

\usepackage{amsmath}

\makeatletter
\count@=`\A
\loop
  \mathcode\count@=\numexpr"7000+\count@\relax
  \advance\count@ by 1
\ifnum\count@>`\Z \else \repeat
\makeatother

\title{A Hilbert-–Mumford theorem for good quotients}
\author{Xucheng Zhang}

\address{School of Mathematical Sciences, Beihang University, Beijing 102206, China}
\address{Email: xuchengz@buaa.edu.cn}

\date{}

\begin{document}

\begin{abstract}
Let a reductive group $G$ with maximal torus $\bT$ act on an algebraic space $X$. For a $N_G(\bT)$-invariant, $\bT$-maximal open subset $U \subseteq X$ with a separated good $\bT$-quotient, we prove that its largest $G$-invariant subset $W(U) \subseteq X$ is open and admits a separated good $G$-quotient as well, and that properness passes from the $\bT$-quotient to the $G$-quotient. This establishes and strengthens two conjectures of Bia{\l}ynicki-Birula. The main ingredient is a Borel envelope construction, valid in arbitrary characteristic. As an application, we extend the computations for Chow rings and intersection numbers beyond projective GIT and apply them to Alexander self-dual compactifications of $M_{0,n}$ from their toric quotients.
\end{abstract}

\maketitle
\linespread{1.15}\selectfont

\section{Introduction}
Let a reductive group $G$ act on a variety $X$. Constructing $G$-invariant open subsets of $X$ that admit good $G$-quotients is a fundamental problem in Geometric Invariant Theory (GIT) \cite[p.~41]{GIT}. For normal complex varieties, a reduction theorem of Bia{\l}ynicki-Birula and \'{S}wi\k{e}cicka \cite[Cor.~5.2]{MR1099443} shows that a $G$-invariant open subset admits a good $G$-quotient if and only if it admits a good $\bT$-quotient, where $\bT \subseteq G$ is a fixed maximal torus. This suggests starting with a $\bT$-invariant open subset $U \subseteq X$ that admits a good $\bT$-quotient, and considering its largest $G$-invariant subset 
\[
W(U):=\bigcap_{g \in G} g.U \subseteq U.
\]
Is $W(U)$ open in $X$, and does it admit a good $G$-quotient? If the good $\bT$-quotient of $U$ is separated, proper, or projective, does the good $G$-quotient of $W(U)$ share that property?

Following Bia{\l}ynicki-Birula \cite[Ch.~12]{MR1925829}, we refer to results that answer these questions affirmatively as \emph{Hilbert--Mumford type} theorems. This terminology originates in the classical Hilbert--Mumford criterion \cite[Ch.~2, Thm.~2.1]{GIT}: for a $G$-linearized ample line bundle $\cL$ on a projective variety $X$, the criterion yields
\begin{equation}\label{eq:intersection}
X^{\sst}(\cL,G) = \bigcap_{g \in G} g.X^{\sst}(\cL,\bT).
\end{equation}
Bia{\l}ynicki-Birula asked, how far this construction extends
beyond ample linearizations. In particular, he conjectured
that $W(U)$ is open in $X$ and admits a good $G$-quotient
when $X$ is proper and $U$ is $N_G(\bT)$-invariant and
$\bT$-maximal, together with a properness assertion when the good $\bT$-quotient of $U$ is proper \cite[Conjs.~12.1 and~12.2]{MR1925829}. Here, $\bT$-maximality means maximality with respect to saturated inclusion among $\bT$-invariant open subsets that admit good $\bT$-quotients. 

More precisely:
\begin{conjecture}[Bia{\l}ynicki-Birula, {\cite[Conjs.~12.1 and~12.2]{MR1925829}}]\label{conj:BB}
Let a connected reductive group $G$ over $\mathbb{C}$ act on a
normal complex variety $X$, and fix a maximal torus $\bT \subseteq G$. Let $U \subseteq X$ be an $N_G(\bT)$-invariant, $\bT$-maximal open subset that admits a good $\bT$-quotient $U \to U/\bT$ with $U/\bT$ separated. If either $X$ or $U/\bT$ is proper, then $W(U)$ is open in $X$ and admits a good $G$-quotient $W(U) \to W(U)/G$ with $W(U)/G$ separated. Moreover, $W(U)/G$ is proper whenever $U/\bT$ is proper.
\end{conjecture}
Earlier results establish these conclusions under different assumptions. For brevity, we write (OE) for the statement that
\begin{center} 
$W(U)$ is open in $X$ and admits a good $G$-quotient $W(U) \to W(U)/G$.
\end{center}
\begin{enumerate}[label=\textup{(\roman*)},leftmargin=*]
\item
For smooth proper $X$, Bia{\l}ynicki-Birula and \'{S}wi\k{e}cicka prove (OE) when $U$ is defined by a generalized moment function \cite{BBS1987-1}; see \cite[Thm.~12.5 and the discussion following Thm.~12.6]{MR1925829}. For $G=\mathrm{SL}_2$ and smooth proper $X$, they prove (OE) with $W(U)/G$ proper if $U$ is $N_G(\bT)$-invariant and $U/\bT$ is proper \cite[Thm.~2]{BBS1992}; see \cite[Thm.~12.3]{MR1925829}.
\item
For $X=\mathbb{P}^n$, they prove (OE) for every $\bT$-maximal $U$ \cite[Thm.~C]{BBS1996}. For smooth projective complex $X$ with $\Pic(X)=\mathbb{Z}$, \'{S}wi\k{e}cicka proves (OE) for $(\bT,2)$-maximal $U$ \cite[Cor.~6.3~(I)]{Swiecicka2001}.
\item
For $\bQ$-factorial complex varieties, Hausen proves (OE) for $(\bT,2)$-maximal $U$, without assuming $N_G(\bT)$-invariance \cite[Thm.~1.1]{Hausen2003}. Here, maximality is taken under saturated inclusion among open $\bT$-invariant subsets whose good $\bT$-quotients have the $A_2$-property, meaning that any two points have a common affine neighbourhood \cite[Def.~2.4]{Hausen2003}. For proper $\bQ$-factorial toric varieties, (OE) holds for every $\bT$-maximal $U$ \cite[Cor.~1.2~(i)]{Hausen2003}.
\item
For normal varieties, Hausen extends \eqref{eq:intersection} to $G$-linearized Weil divisors and $G$-linearized finitely generated groups of Weil divisors \cite[Thm.~4.1]{Hausen2004}. For connected semisimple $G$, he also proves (OE) when $U$ is $N_G(\bT)$-invariant, $qp$-maximal or $d$-maximal \cite[Def.~5.1 and Thm.~5.2]{Hausen2004}. The resulting $W(U)/G$ is quasi-projective or divisorial, respectively.
\item
Suppose $G$ is connected semisimple and $U$ is a $N_G(\bT)$-invariant open subset with projective good $\bT$-quotient. If $X$ is smooth, Bia{\l}ynicki-Birula and \'{S}wi\k{e}cicka show (OE) with $W(U)/G$ projective \cite{BBS1995}; see \cite[Thm.~12.4~(4) and the discussion following it]{MR1925829}. Hausen extends these conclusions to normal $X$ and shows that $X=G.U$ and $U=X^{\sst}(\cL,\bT)$ for a $G$-linearized ample line bundle $\cL$ \cite[Thm.~5.4 and Cor.~5.5]{Hausen2004}.
\end{enumerate}

Our main result proves Bia{\l}ynicki-Birula's conjectures \Cref{conj:BB} in full generality. In fact, it establishes them in a more general form: it requires neither normality nor properness of $X$, and it applies to algebraic spaces.
\begin{theorem}[\Cref{cor:separated,cor:proper}]
Let $k$ be an algebraically closed field of characteristic zero. Let a connected reductive group $G$ over $k$ act on a separated algebraic space $X$ of finite type over $k$. Fix a maximal torus $\bT \subseteq G$. Let $U \subseteq X$ be an $N_G(\bT)$-invariant, $\bT$-maximal open subset admitting a good $\bT$-quotient $U \to U/\bT$ with $U/\bT$ separated. Then $W(U)$ is open in $X$, $\bT$-saturated in $U$, and admits a good $G$-quotient $W(U) \to W(U)/G$ with $W(U)/G$ separated. Moreover, $W(U)/G$ is proper whenever $U/\bT$ is proper.
\end{theorem}
In the main text we prove a more refined characteristic independent version of this result, and have taken care to state the intermediate results under the precise hypotheses needed for each conclusion. In particular, properness of $U/\bT$ implies properness of $W(U)/G$ without any maximality assumption on $U$.

The main geometric input is the Borel envelope
\[
\hU:=\bigcap_{B \in \BT} B.U.
\]
First we prove that $\hU$ has a separated good $\bT$-quotient and that $U$ is $\bT$-saturated in $\hU$ (\Cref{thm:envelope}). For each Borel $B$, unipotent contractions modify an $S$- and $\Theta$-testing for $[\hU/\bT]$ into one for $[U/\bT]$. Opposite unipotent contractions modify the $S$-testing on the two charts $D(s)$ and $D(t)$ of the punctured atlas $st=\pi$ in the $S$-testing, and a one-sided contraction together with the description of the cocharacter-fixed locus handles the $\Theta$-testing. Undoing the modifications gives extensions in $X$ with special value in $B.U$. Separatedness of $X$ identifies the extensions, so their common value at the unique closed point lies in $\hU$. This gives the two properties required by the existence of good moduli space \cite{AHLH23}. We prove saturation by checking cocharacter limits.

Either $\bT$-maximality of $U$ or properness of $U/\bT$ gives
$U=\hU$. The complement of $W(U)$ is then a finite union of images of the projective incidence morphisms $G \times^B (X \setminus B.U) \to X$, so $W(U)$ is open in $X$ (\Cref{prop:open}). For a normalizer-invariant $U$, consider a cocharacter limit in $U$ of a point of $W(U)$. The centralizer orbit of the limit stays in $U$ by connectedness. If the limit were outside $W(U)$, a fixed flag in its incidence fibre would produce a centralizer translate outside $U$. This proves $\bT$-saturation (\Cref{prop:E-and-S}). Conjugacy of cocharacters transfers $\Theta$-reductivity from the quotient stack by $\bT$ to the quotient stack by $G$, while Cartan decomposition transfers $S$-completeness \cite{Cartan-decomp}. The existence criterion \cite{AHLH23} then gives a separated good $G$-quotient in characteristic zero.

Finally we show the properness of $U/\bT$ passes to that of $W(U)/G$ (\Cref{prop:proper-quotient}). If the torus stabilizers are finite, the incidence construction gives a top equivariant Chern class that vanishes on the boundary $U \setminus W(U)$. Its degree on the $\bT$-quotient of the closure of a $G$-orbit over the fraction field of a discrete valuation ring is positive. Conservation of number forces the special fibre of the orbit closure to meet $W(U)$. Relative GIT on a product with an auxiliary projective $G$-variety reduces to the finite-stabilizer case. This statement holds in arbitrary characteristic and gives properness of the good $G$-quotient in characteristic zero.

The example in \Cref{prop:counterexample} disproves the additional assertion in Bia{\l}ynicki-Birula's conjecture
\cite[Conj.~12.1]{MR1925829} that $W(U)$ is either empty or
$G$-maximal for an $N_G(\bT)$-invariant, $\bT$-maximal $U$,
even when $X$ is smooth and projective. As a bonus, we also find that in characteristic zero, every good $G$-set is a $G$-saturated open subset of $W(U)$ for some $U$ that is maximal under $\bT$-saturated inclusion among $N_G(\bT)$-invariant good $\bT$-sets (\Cref{cor:normalizer-domains}).

As an application, when the torus action is free and $U/\bT$ is proper, boundary vanishing and the same orbit-degree calculation give a Chow-ring presentation and an integration formula for $W(U)/G$ in terms of $U/\bT$ (\Cref{thm:chow-application}). The torus quotients associated with Alexander self-dual compactifications of $M_{0,m}$ are toric. We use their explicit Chow rings to compute the intersection numbers of a non-projective small resolution of the Segre cubic (\Cref{prop:configuration-application}).

\subsection*{Organization of the paper}
\Cref{sec:preliminaries} recalls the basic facts about quotient stacks and reductive groups. We prove the key Borel envelope lemma in \Cref{sec:borel-envelope} and use it in \Cref{sec:statements} to prove openness, saturation, and the existence of (separated or proper) good quotients. That section concludes with a counterexample to Bia{\l}ynicki-Birula's additional $G$-maximality assertion
(\Cref{prop:counterexample}) and a description of all good $G$-sets (\Cref{sec:normalizer-domains}). In \Cref{sec:chow-application}, we derive the Chow-ring and integration formulas and apply them to Alexander self-dual compactifications of $M_{0,m}$.

\subsection*{Conventions}
Unless otherwise specified, let $k$ be an algebraically closed field, $G$ be a connected reductive $k$-group, $\bT \subseteq G$ be a fixed maximal torus, $N_G(\bT)$ be its normalizer, and $W:=N_G(\bT)/\bT$ be the Weyl group. Let $X$ be a separated algebraic space of finite type over $k$ equipped with a $G$-action. Denote by $\BT$ the finite set of Borel subgroups of $G$ containing $\bT$. A variety over $k$ means a reduced separated scheme of finite type over $k$.

\subsection*{AI declarations}
The idea of using the Borel envelope as a bridge and of applying \cite{AHLH23} to prove the existence of (separated or proper) good quotients in the proof of Bia{\l}ynicki-Birula's conjectures is due to the author. ChatGPT 6.1 Sol was used to (i) identify the missing $S$-completeness assumption in an earlier version of \Cref{lem:fixed}, (ii) construct the counterexample in \Cref{prop:counterexample}, and (iii) work out the examples accompanying \Cref{prop:configuration-application}. Moreover, our earlier proof of \Cref{prop:proper-quotient} required assuming the existence of the good $G$-quotient $W(U)/G$ and proved its properness using a positive degree function on the Chow group $\CH_0(W(U)/G)$. ChatGPT 6.1 Sol then adapted these arguments, and provided an alternative proof (which is also the current proof) that allows us to verify the valuative criterion for $[W(U)/G]$ directly. It also assisted with proofreading.

\subsection*{Acknowledgements}
The author would like to express sincere gratitude to Carol Pan for the constant encouragement and helpful conversations throughout the preparation of this paper, which helped shape and finalize \Cref{lem:torus-to-group}. The influence of \cite{AHLH23} and related works should be apparent from the text, for which we are very grateful.
\section{Preliminaries}\label{sec:preliminaries}
\subsection{Good quotients vs. Good moduli spaces}
We study the good $G$-quotients of $X$ by passing to the adequate or good moduli spaces of the quotient stack $[X/G]$, and then to apply the existence criterion for such quotient stacks established in \cite{AHLH23}. We include a proof of the
following standard result for completeness.
\begin{lemma}[Good quotients and adequate moduli spaces]\label{lem:good-quotient-adequate}
Let $\Bbbk$ be a field, let $H$ be a reductive group over $\Bbbk$, and let $Z$ be a quasi-separated algebraic space of finite type over $\Bbbk$ with a $H$-action. Then $Z$ admits a good $H$-quotient $q: Z \to Z/H$ if and only if $[Z/H]$ admits an adequate moduli space $\pi: [Z/H] \to Z//H$. In this case,
\begin{enumerate}[label=\textup{(\roman*)},leftmargin=*]
\item
there is a unique isomorphism $Z/H \simeq Z//H$ identifying $q$ with the composition
\[
Z \to [Z/H] \xrightarrow{\pi} Z//H.
\]
\item
$\pi$ is a good moduli space if and only if every closed point of $[Z/H]$ has a linearly reductive stabilizer.
 \end{enumerate}
\end{lemma}

\begin{proof}
Suppose first that $q: Z \to Z/H$ is a good quotient. Then $q$ is affine and
\[
\cO_{Z/H} \xrightarrow{\sim} (q_*\cO_Z)^H.
\]
Since $H$ is geometrically reductive, applying \cite[Thm.~9.1.4]{Alp14} over $Z/H$ shows that
\[
[Z/H] \to \Spec_{Z/H} \left( (q_*\cO_Z)^H \right)=Z/H
\]
is an adequate moduli space.

Conversely, suppose that $\pi: [Z/H] \to Z//H$ is an adequate moduli space. The canonical morphism $a: Z \to [Z/H]$ is a $H$-torsor, hence affine. Hence $q:=\pi \circ a: Z \to Z//H$ is adequately affine by \cite[Prop.~4.2.1]{Alp14}, and therefore affine by \cite[Thm.~4.3.1]{Alp14}. Moreover,
\[
\cO_{Z//H} \xrightarrow{\sim} \pi_* \cO_{[Z/H]}=(q_*\cO_Z)^H.
\]
Thus $q$ is a good quotient.

The canonical identification in (i) follows from the
universal property of adequate moduli spaces for morphisms to algebraic spaces \cite[Thm.~3.12]{AHR2026}.

Finally, $\pi$ has affine diagonal. Indeed, its pullback
along the presentation
\[
Z \times_{Z//H} Z \to [Z/H] \times_{Z//H} [Z/H]
\]
is the action map $H \times_\Bbbk Z \to Z \times_{Z//H} Z$ sending $(h,z) \mapsto (h.z,z)$, which is affine because its source and target are affine over $Z//H$. The assertion in (ii) therefore follows from \cite[Thm.~4.21]{AHR2026}.
\end{proof}
In particular, there is a simple criterion for the existence of a good quotient under a torus action.
\begin{corollary}\label{cor:quotient-good-T}
Let $\Bbbk$ be a field, let $T$ be a torus over $\Bbbk$, and let $Z$ be a separated algebraic space of finite type over $\Bbbk$ with a $T$-action. Then $[Z/T]$ has unpunctured inertia, and its every closed point has a linearly reductive stabilizer. Consequently, $[Z/T]$ is locally reductive.

In particular, $Z$ admits a good $T$-quotient (resp., a separated good $T$-quotient) if and only if $[Z/T]$ is $\Theta$-reductive (resp., $\Theta$-reductive and S-complete).
\end{corollary}
\begin{proof}
Since $Z$ is separated, $[Z/T]$ has affine diagonal. The stabilizer of every geometric point of $[Z/T]$ is a closed subgroup scheme of a split torus, hence diagonalizable \cite[Exp.~IX, Prop.~8.1]{SGA3-II}. It is therefore linearly reductive \cite[Exp.~I, Thm.~5.3.3]{SGA3-I}. Since linear reductivity can be checked after a field extension, this proves the assertion on closed points. Consequently, $[Z/T]$ is locally reductive by \cite[Thm.~2.2 and Rmk.~2.6]{AHLH23}.

For unpunctured inertia, we consider a local testing $p: (U,u) \to ([Z/T],z)$ as in \cite[Def.~3.52]{AHLH23}. Commutativity of $T$ identifies the automorphism group of the $T$-torsor corresponding to $p$ with $T_U$. Separatedness of $Z$ then makes
\[
\Aut_{[Z/T]}(p) \subseteq T_U
\]
a closed subgroup scheme. Let $H$ be a connected component of $\Aut_{[Z/T]}(p)$. Choose a geometric point $\bar{h} \in H(K)$ for some algebraically closed field $K/\Bbbk$, lying over $\bar{u} \in U(K)$. Let $D \subseteq \Aut_{[Z/T]}(p)_{\bar{u}}$ be the connected component containing $\bar{h}$. Its image in $\Aut_{[Z/T]}(p)$ is connected and meets $H$, hence lies in $H$. Since $\Aut_{[Z/T]}(p)_{\bar{u}}$ is diagonalizable over $K$, it is isomorphic to $\mathbb{G}_{m,K}^r \times F$ for some integer $r$ and finite diagonalizable group $F$. Thus $D$ contains a point $d$ of finite order (this is not clear a priori, since $D$ need not be a subgroup). Choose an integer $n>0$ with $d^n=1$.

The subgroup scheme
\[
\Aut_{[Z/T]}(p)[n]=\Aut_{[Z/T]}(p) \cap T_U[n]
\]
is finite over $U$, being closed in the finite group scheme
$T_U[n]$. The closure of $d$ in $\Aut_{[Z/T]}(p)[n]$ is contained in $H$ and has non-empty closed image in $U$. Since $U$ is local, this image contains $u$. Thus every connected component of $\Aut_{[Z/T]}(p)$ meets the closed fiber, proving unpunctured inertia.

Therefore, $Z$ admits a good $T$-quotient if and only if $[Z/T]$ admits an adequate moduli space (\Cref{lem:good-quotient-adequate}), if and only if $[Z/T]$ is $\Theta$-reductive (\cite[Thm.~4.1]{AHLH23}). The assertions on separated follows from \cite[Thm.~5.4]{AHLH23}.
\end{proof}

\subsection{The $S$-completeness test}
\label{sub:repre-S-testing}
Let $\Bbbk$ be a field. Let $R$ be a DVR over $\Bbbk$ with fraction field $K$, residue field $\kappa$, and uniformizer $\pi$. Define
\[
\STR:=\left[ \Spec \left( R[s,t]/(st-\pi) \right)/\Gm \right] \text{ with } a.(s,t)=(a.s,a^{-1}.t).
\]
Denote by $0 \in \STR$ the closed substack cut out by $s=t=0$. The opens $D(s)$ and $D(t)$ give two copies of $\Spec (R)$, whose intersection is $\Spec (K)$. Thus
\[
\STR^\circ := \STR \setminus \{0\} \simeq \Spec(R) \cup_{\Spec(K)} \Spec(R).
\]
A morphism $f^\circ: \STR^\circ \to \cX$ to an algebraic stack $\cX$ over $\Bbbk$ is therefore given by its restrictions $\xi, \xi': \Spec(R) \to \cX$ to the loci $s \neq 0$ and $t \neq 0$, respectively, together with an isomorphism $\xi_K \simeq \xi'_K$ \cite[\S 3.5]{AHLH23}.

Now suppose $\cX=[Z/T]$, where $T$ is a split torus over $\Bbbk$. Since $\Pic(R)=0$, the $T$-torsors underlying $\xi$ and $\xi'$ are trivial. After choosing trivializations, the maps $\xi$ and $\xi'$ are represented by $x_R,\widetilde{y}_R \in Z(R)$, respectively, and the generic isomorphism is realized by an element $\tau \in T(K)$ such that $\widetilde{y}_K=\tau.x_K$. Write $\tau=\varepsilon\lambda(\pi)$, where $\varepsilon \in T(R)$ and $\lambda:\Gm\to T$ is a cocharacter. Change the trivialization of the $T$-torsor underlying $\xi'$ so that the transition element becomes $\varepsilon^{-1}\tau=\lambda(\pi)$. In this trivialization,
$\xi'$ is represented by $y_R:=\varepsilon^{-1}.\widetilde{y}_R$. Thus
\begin{equation}\label{eq:Sdata}
x_R,y_R\in Z(R) \text{ and } y_K=\lambda(\pi).x_K.
\end{equation}

The canonical atlas $\Spec \left( R[s,t]/(st-\pi) \right) \to \STR$ is a $\Gm$-torsor. Let $P_{\lambda}$ be the $T$-torsor on $\STR$ obtained by extending the structure group of this $\Gm$-torsor along $\lambda$. Equivalently, it is classified by
\[
\STR \to B\Gm \xrightarrow{\lambda} BT.
\]
Trivialize $P_{\lambda}$ over the loci $s \neq 0$ and $t \neq 0$ using the sections of the atlas given by $(1,\pi)$ and $(\pi,1)$, respectively. Over $K$ we have $(\pi,1)=\pi(1,\pi)$, so the transition element from the first trivialization to the second is $\lambda(\pi)$. The chosen trivializations of the $T$-torsor $P_{f^\circ}$ underlying $f^\circ$ have the same transition element, so it identifies with $P_{\lambda}|_{\STR^\circ}$. Under this identification, $f^\circ$ is represented by the $\lambda$-equivariant morphism
\[
F^\circ: \Spec \left( R[s,t]/(st-\pi) \right) \setminus \{0\}\to Z \text{ given by } 
F^\circ(s,t)=
\begin{cases}
\lambda(s).x_R & \text{on } D(s), \\
\lambda(t)^{-1}.y_R & \text{on } D(t).
\end{cases}
\]
The formulas agree on the overlap $D(s) \cap D(t)$ by $st=\pi$ and \eqref{eq:Sdata}.

A filling $f: \STR \to [Z/T]$ of $f^\circ$ is equivalent to an
extension $F: \Spec \left( R[s,t]/(st-\pi) \right) \to Z$ of $F^\circ$ satisfying
\begin{equation}\label{eq:equiv}
F(a.s,a^{-1}.t)=\lambda(a).F(s,t).
\end{equation}
Indeed, for a filling $f$, the prescribed identification of its underlying torsor $P_f$ with $P_{\lambda}$ on $\STR^\circ$ extends uniquely over $\STR$. This follows by applying \cite[Prop.~3.44 (1)]{AHLH23} to the affine morphism
$\underline{\Isom}_T(P_f,P_{\lambda}) \to \STR$. Under this identification, $f$ gives the $\lambda$-equivariant map $F$. Conversely, the $\lambda$-equivariance of $F$ induces a $T$-equivariant map $P_{\lambda} \to Z$. This map and the $T$-torsor $P_{\lambda}$ define a morphism $f: \STR \to [Z/T]$ extending $f^\circ$. The resulting square is $2$-commutative
\[
\begin{tikzcd}
\Spec \left( R[s,t]/(st-\pi) \right) \ar[r,"F"] \ar[d] & Z \ar[d] \\
\STR \ar[r,"f"'] & \left[ Z/T \right].
\end{tikzcd}
\]
Its restriction to the puncture is the corresponding square for $F^\circ$ and $f^\circ$, see also \cite[Proof of Prop.~2.9]{HM-on-stack}. If $Z$ is separated, $F$ is unique because the punctured atlas is schematically dense.

Suppose $T \subseteq Q$ and the $T$-action on $Z$ is the restriction of a $Q$-action. Let $H: \Spec \left( R[s,t]/(st-\pi) \right) \to Q$ be equivariant for the conjugation action of $\Gm$ on $Q$ via $\lambda$, so that
\[
H(a.s,a^{-1}.t)=\lambda(a) H(s,t) \lambda(a)^{-1}.
\]
If $F$ satisfies \eqref{eq:equiv}, then so do the pointwise translates $H.F$ and $H^{-1}.F$.
\begin{lemma}[Hartogs uniqueness]\label{lem:hartogs}
Let $j: U \hookrightarrow S$ be an open immersion of algebraic
stacks over $\Bbbk$ such that $\cO_S \xrightarrow{\sim} j_*\cO_U$ is an isomorphism. If $\cX$ is an algebraic stack over $\Bbbk$ with affine diagonal, then for any two morphisms $h_1,h_2: S \to \cX$, restriction induces a bijection
\[
j^*: \Isom(h_1,h_2) \xrightarrow{\sim} \Isom(h_1|_U,h_2|_U).
\]

In particular, this applies to $\STR^\circ \hookrightarrow \STR$. Let $f: \STR \to [Z/T]$ be a morphism with underlying $T$-torsor $P_f$ over $\STR$, and let $\lambda: \Gm \to T$ be the cocharacter associated to $f|_{\STR^\circ}$
in \eqref{eq:Sdata}. The isomorphism
\[
\iota^\circ: P_f|_{\STR^\circ} \xrightarrow{\sim} P_{\lambda}|_{\STR^\circ}
\]
given by the chosen trivializations extends uniquely to an
isomorphism $\iota: P_f \xrightarrow{\sim} P_{\lambda}$.
\end{lemma}

\begin{proof}
The general assertion is the observation in \cite[Proof of Prop.~3.17(2)]{AHLH23}. For $\STR^\circ \hookrightarrow \STR$, the condition on structure sheaves can be checked on the smooth atlas $\Spec \left( R[s,t]/(st-\pi) \right)$. It follows from Hartogs' lemma because the atlas is regular and the omitted point has codimension two. The torsor assertion follows by taking $\cX=BT$, which has affine diagonal.
\end{proof}

\subsection{Collections on reductive groups}
For a cocharacter $\lambda: \Gm \to \bT$, we define
\begin{gather*}
\ZG:=\left\{ g \in G: g=\lambda(a)g\lambda(a)^{-1} \ \forall a \right\}, \\
\PGG:=\left\{ g \in G: \exists \lim_{a \to 0} \lambda(a)g\lambda(a)^{-1} \right\} \text{ and } \PGg:=\left\{g \in G: \exists \lim_{a \to 0} \lambda(a)^{-1} g\lambda(a)\right\}.
\end{gather*}
Since $G$ is reductive, the groups $P_G(\lambda)$ and $P_G(-\lambda)$ are opposite connected parabolic subgroups containing $\bT$, with common Levi subgroup $\ZG$. The limit maps $P_G(\pm\lambda) \to \ZG$ are the Levi projections, and their kernels $U_G(\pm\lambda)$ are the unipotent
radicals. In particular,
\[
P_G(\pm\lambda)=\ZG\ltimes U_G(\pm\lambda)
\]
\cite[Thm.~4.1.7 and Exs.~4.1.9 and~5.2.2]{Conrad}.
For any $u_\pm \in U_G(\pm \lambda)(k)$, the contraction maps
\begin{align*}
c_\lambda^+: \Gm \to G \text{ sending } a \mapsto \lambda(a)u_+\lambda(a)^{-1} \\
c_\lambda^-: \Gm \to G \text{ sending } a \mapsto \lambda(a)^{-1}u_-\lambda(a)
\end{align*}
therefore extend to $\A^1$ with $c_\lambda^\pm(0)=1_G$.

If $B$ is a Borel subgroup of $G$ containing $\bT$, then $B \cap \ZG$ is a Borel subgroup of $\ZG$ containing $\bT$
\cite[Thm.~6.4.7~(ii)]{Springer}. Conversely, if $B_\lambda$
is a Borel subgroup of $\ZG$ containing $\bT$, its inverse image $B_\lambda U_G(\pm\lambda)$ under either Levi projection is a Borel subgroup of $P_G(\pm\lambda)$ and hence of $G$.

\begin{lemma}\label{lem:fixed-point}
Let $B \subseteq G$ be a Borel subgroup containing $\bT$, and let $\lambda: \Gm \to \bT$ be a cocharacter. Every $\lambda$-fixed geometric point of $G/B$ is of the form $\ell n B$ with $\ell \in \ZG$ and $n \in N_G(\bT)$.
\end{lemma}

\begin{proof}
If $gB$ is fixed by $\lambda$, then its stabilizer $gBg^{-1}$ contains $\lambda(\Gm)$. Choose a maximal torus $S$ of $gBg^{-1}$ containing $\lambda(\Gm)$. Then $S$ and $\bT$ are maximal tori of $\ZG$, so there is $\ell \in \ZG$ with $\ell^{-1}S\ell=\bT$ \cite[Thm.~6.4.1]{Springer}. The Borel subgroup $\ell^{-1}gBg^{-1}\ell$ contains $\bT$, so it equals $nBn^{-1}$ for some $n \in N_G(\bT)$ \cite[Cor.~6.4.12]{Springer}. Since $B$ is self-normalizing \cite[Thm.~6.4.9]{Springer}, we have $n^{-1}\ell^{-1}g\in B$, and hence $gB=\ell nB$.
\end{proof}

\begin{lemma}\label{lem:constants}
Let $V$ be an irreducible algebraic space locally of finite type over $k$. Given finitely many field extensions $K_i/k$ and non-empty open subsets $O_i \subseteq V_{K_i}$, there exists $v \in V(k)$ such that $v_{K_i} \in O_i(K_i)$ for every $i$.
\end{lemma}

\begin{proof}
Each projection $p_i: V_{K_i} \to V$ is open, since it is
the base change of the universally open morphism $\Spec (K_i)\to \Spec(k)$ \cite[\href{https://stacks.math.columbia.edu/tag/06DN}{Tag~06DN}]{sp}. By irreducibility, the intersection
$\cap_i p_i(O_i)$ is a non-empty open subspace of $V$. An \'{e}tale atlas of this intersection is a non-empty scheme locally of finite type over $k$, so it has a $k$-point. Let
$v \in V(k)$ be its image. For each $i$, the fibre of $p_i$ over $v$ is $\Spec (K_i)$, whose unique point is $v_{K_i}$. Since $v \in p_i(O_i)$, we have $v_{K_i} \in O_i(K_i)$.
\end{proof}
\section{The key lemma}\label{sec:borel-envelope}

\begin{definition}
Let $U \subseteq X$ be an open subset. Its \emph{Borel envelope} and \emph{$G$-invariant part} are
\[
\hU:=\bigcap_{B \in \BT} B.U \text{ and } W(U):=X \setminus G.(X \setminus U).
\]
\begin{enumerate}[label=\textup{(\roman*)},leftmargin=*]
\item
The action map $B \times X \to X$ is the composite of the automorphism $(b,x) \mapsto (b,b.x)$ and the open projection
to $X$. Thus $B.U$ is a $B$-invariant open subset of $X$ containing $U$. Since $\BT$ is finite and every $B \in \BT$ contains $\bT$, the Borel envelope $\hU$ is a $\bT$-invariant open subset of $X$ containing $U$.
\item
The subset $W(U)$ is the largest $G$-invariant subset of $U$. Its geometric points are precisely the geometric points $x \in X$ such that $G.x \subseteq U$.
\end{enumerate}

\end{definition}
\begin{definition}\label{def:H-maximal}
Let $H \subseteq G$ be a closed subgroup.
\begin{enumerate}[label=\textup{(\roman*)},leftmargin=*]
\item
A $H$-invariant open subset $U \subseteq X$ is called a \emph{good $H$-set} if it admits a good $H$-quotient $U \to U/H$ with $U/H$ separated.
\item
A good $H$-set $U \subseteq X$ is called \emph{maximal} if every good $H$-set containing $U$ as a $H$-saturated open subset equals $U$.
\end{enumerate}
\end{definition}
The main result in this section is to show $\hU$ is a good $\bT$-set whenever $U$ is. By \Cref{cor:quotient-good-T}, it suffices to prove that $[\hU/\bT]$ is $\Theta$-reductive and $S$-complete. For the $\Theta$-reductivity, we use the following description of the $\lambda$-fixed loci in $\hU$.
\begin{lemma}[Fixed points of Borel envelope]\label{lem:fixed}
Let $U \subseteq X$ be a $\bT$-invariant open subset such that $[U/\bT]$ is S-complete. For any cocharacter $\lambda: \Gm \to \bT$, we have
\[
\hU \cap X_\lambda = \bigcap_{B \in \BT} (B \cap \ZG).(U \cap X_\lambda)
\]
as open subspaces of the $\lambda$-fixed locus $X_\lambda$.
\end{lemma}

\begin{proof}
For each $B \in \BT$, we have $(B \cap \ZG).(U \cap X_\lambda) \subseteq (B.U) \cap X_\lambda$. Then taking intersections over $B \in \BT$ gives that 
\[
\bigcap_{B \in \BT} (B \cap \ZG).(U \cap X_\lambda) \subseteq \bigcap_{B \in \BT} \left( (B.U) \cap X_\lambda \right) = \left( \bigcap_{B \in \BT} B.U \right) \cap X_\lambda = \hU \cap X_\lambda.
\]
This gives one inclusion. Both sides are open in $X_\lambda$, so it suffices to check the reverse inclusion over any algebraically closed field $K/k$.
\begin{claim}\label{claim:y}
If $y \in X_\lambda(K)$ such that $u_\pm.y \in U(K)$ for some $u_\pm \in U_G(\pm \lambda)(K)$, then $y \in U(K)$.
\end{claim} 
\begin{proof}[Proof of \Cref{claim:y}]
Let $R:=K[[\pi]]$. The contraction maps $c_\lambda^\pm$ of $u_\pm \in U_G(\pm \lambda)(K)$ define a $\lambda$-equivariant morphism
\[
F_y: \Spec \left( R[s,t]/(st-\pi) \right) \to X \text{ sending } (s,t) \mapsto c_\lambda^+(s)c_\lambda^-(t).y.
\]
such that $F_y(1,0)=u_+.y$ and $F_y(0,1)=u_-.y$. By assumption, $F_y$ maps the punctured atlas into $U$. Since $y \in X_\lambda$, it follows that $F_y$ is $\lambda$-equivariant. Hence $F_y$ descends to $\overline{F}_y: \STR \to [X/\bT]$ and it restricts to $\overline{F}_y^\circ: \STR^\circ \to [U/\bT]$. By S-completeness of $[U/\bT]$, the restriction $\overline{F}_y^\circ$ extends to $\STR \to [X/\bT]$. Viewed as morphisms to $[X/\bT]$, this extension and $\overline F_y$ are isomorphic by \Cref{lem:hartogs}. Consequently, $F_y(0,0)=y \in U(K)$.
\end{proof}
Let $x \in (\hU \cap X_\lambda)(K)$ and fix $B \in \BT$. Let $B_\lambda:=B \cap \ZG$. For either sign, the condition
\[
u_\pm.(\ell.x) \in U(K) \text{ for some } u_\pm \in U_G(\pm\lambda)(K)
\]
defines a non-empty open subset of $(B_\lambda)_K$ on
$K$-points. Indeed, openness follows by projecting the inverse
image of $U_K$ under $(\ell,u) \mapsto u.(\ell.x)$
along the smooth projection to $(B_\lambda)_K$. Non-emptiness
follows from $x \in \hU(K)$, since $U_G(\pm \lambda)B_\lambda$
are Borels containing $\bT$.

By irreducibility of $(B_\lambda)_K$, choose $\ell \in B_\lambda(K)$ satisfying both conditions. Then $y=\ell.x$ is fixed by $\lambda$, and \Cref{claim:y} gives $y \in U(K)$. Hence $x=\ell^{-1}.y$ lies in $B_\lambda.(U\cap X_\lambda)$. This holds for every $B \in \BT$, proving the reverse inclusion.
\end{proof}
Now we can state and prove the main result of this section.
\begin{lemma}[Borel envelope]\label{thm:envelope}
Let $U \subseteq X$ be a good $\bT$-set. Then its Borel envelope $\hU \subseteq X$ is a good $\bT$-set, and $U$ is $\bT$-saturated in $\hU$. In particular, if $U$ is maximal, then $U=\hU$.
\end{lemma}

\begin{proof}
By \Cref{cor:quotient-good-T}, $[U/\bT]$ is $S$-complete and $\Theta$-reductive, and it suffices to verify these properties for $[\hU/\bT]$. We show that $S$-completeness of $[U/\bT]$ implies $S$-completeness of $[\hU/\bT]$, and $\Theta$-reductivity together with $S$-completeness of $[U/\bT]$ implies $\Theta$-reductivity of $[\hU/\bT]$. Indeed, the idea to verify both properties is simple. In either $S$- or $\Theta$-testing, we construct an extension to $X$ for every $B \in \BT$, arranging that its value at the unique closed point lies in $B.U$. These extensions must coincide since $X$ is separated, so their common value at the unique closed point lies in $\hU$.

For a cocharacter $\lambda: \Gm \to \bT$ and $B \in \BT$, we write $B_\lambda=B \cap \ZG$ and $U_\lambda^\pm=U_G(\pm \lambda)$, so that $B_\lambda U_\lambda^\pm \in \BT$.

\begin{itemize}
\item
\textsc{S-completeness.} 
Let $f^\circ: \STR^\circ \to [\hU/\bT]$ be an S-testing morphism. As in \Cref{sub:repre-S-testing}, choose $x_R, y_R \in \hU(R)$ and a cocharacter $\lambda: \Gm \to \bT$ with $y_K=\lambda(\pi).x_K$. These choices identify the $\bT$-torsor $P_{f^\circ}$ underlying $f^\circ$ with $P_{\lambda}|_{\STR^\circ}$ and represent $f^\circ$ by a $\lambda$-equivariant map
\[
F^\circ: \Spec \left( R[s,t]/(st-\pi) \right) \setminus \{0\}\to \hU.
\]
Fix $B \in \BT$. The two conditions on the tuples $(\ell,u_+,u_-)$
\begin{equation}\label{cond-on-tuple}
(\ell u_+).x_\kappa \in U_\kappa \text{ and } (\ell u_-).y_\kappa \in U_\kappa
\end{equation}
define a non-empty open subset of $(B_{\lambda} \times U_\lambda^+ \times U_\lambda^-)_\kappa$. Indeed, non-emptiness can be checked over an algebraic closure of $\kappa$, where it follows from $x_\kappa \in (B_{\lambda} U_\lambda^+).U$ and $y_\kappa \in (B_{\lambda} U_\lambda^-).U$. By \Cref{lem:constants}, choose a triple $(\ell,u_+,u_-)$ over $k$ satisfying both conditions. Using the contraction maps $c_\lambda^\pm$ of $u_\pm$, we define
\[
H_B: \Spec \left( R[s,t]/(st-\pi) \right) \to G \text{ sending } (s,t) \mapsto \ell c_\lambda^+(s) c_\lambda^-(t).
\]
This map is equivariant for conjugation via $\lambda$ and $H_B(0)=\ell$.

Let $\eta_R:=H_B(1,\pi) \in G(R)$ and $\eta'_R:=H_B(\pi,1) \in G(R)$. Both translates $\eta_R.x_R$ and $\eta'_R.y_R$ lie in $U$, as their closed points are $(\ell u_+)_\kappa.x_\kappa$ and $(\ell u_-)_\kappa.y_\kappa$ respectively, which lie in $U$ by \eqref{cond-on-tuple}. Consider the twisted morphism
\[
F_B^\circ:=H_B.F^\circ: \Spec \left( R[s,t]/(st-\pi) \right) \setminus \{0\} \to \hU
\]
Its restrictions along $(1,\pi)$ and $(\pi,1)$ take values in
$U$ because their closed points are $(\ell u_+).x_\kappa$
and $(\ell u_-).y_\kappa$, respectively. Since $F_B^\circ$ is $\lambda$-equivariant and $\bT$-invariant, the entire punctured atlas maps into $U$. Then $F_B^\circ$ descends to $f_B^\circ: \STR^\circ \to [U/\bT]$ and its underlying $\bT$-torsor is canonically identified with $P_\lambda|_{\STR^\circ}$.

By S-completeness, the morphism $f_B^\circ$ extends to $f'_B: \STR \to [U/\bT]$. The prescribed identification of $\bT$-torsors $P_{f_B^\circ} \simeq P_\lambda|_{\STR^\circ}$ extends uniquely to $\STR$ as $P_{f'_B} \simeq P_\lambda$ by \Cref{lem:hartogs}. The filling $f'_B$ therefore gives a $\lambda$-equivariant morphism $F'_B: \Spec \left( R[s,t]/(st-\pi) \right) \to U$ that extends $F_B^\circ$. Twisting back gives a $\lambda$-equivariant morphism
\[
F_B:=H_B^{-1}.F'_B: \Spec \left( R[s,t]/(st-\pi) \right) \to X
\]
extending $F^\circ$ and has $F_B(0)=H_B^{-1}(0).F'_B(0) \in \ell^{-1}.U \subseteq B.U$.

Let $B \in \BT$ vary. The resulting morphisms $F_B$ agree on the schematically dense punctured atlas $\Spec \left( R[s,t]/(st-\pi) \right) \setminus \{0\}$, so they coincide everywhere by separatedness of $X$. Denote this common morphism by $F: \Spec \left( R[s,t]/(st-\pi) \right) \to X$. Since
\[
F(0) \in \bigcap_{B \in \BT} B.U=\hU.
\]
and its restriction to the puncture atlas already takes values there, $F$ factors through $\hU \subseteq X$ and descends to $f: \STR \to [\hU/\bT]$ such that $f|_{\STR^\circ} \simeq f^\circ$. This shows that $[\hU/\bT]$ is S-complete. Uniqueness follows from \Cref{lem:hartogs}.
\item
\textsc{$\Theta$-reductivity.} By \cite[Prop.~3.13]{AHLH23} and the valuative criterion, it suffices to prove that for any cocharacter $\lambda: \Gm \to \bT$ and $x_R \in \hU(R)$, every $\lambda$-equivariant map $F_K: \A^1_K \to \hU$ such that $F_K(1_K)=x_K$ extends to $F: \A^1_R \to \hU$. Let $y_K=F_K(0_K) \in \hU$.

Fix $B \in \BT$. The two conditions on the pairs $(\ell,u)$
\[
(\ell u).x_\kappa \in U_\kappa \text{ and } \ell.y_K \in U_K
\]
define non-empty open subsets of $(B_\lambda \times U_\lambda^+)_\kappa$ and $(B_\lambda \times U_\lambda^+)_K$, respectively. The first one is non-empty because $B_\lambda U_\lambda^+ \in \BT$. The second one is non-empty by
\Cref{lem:fixed} (this requires the S-completeness of $[U/\bT]$), since $y_K$ is $\lambda$-fixed. By \Cref{lem:constants}, we can choose $(\ell,u) \in (B_\lambda \times U_\lambda^+)(k)$ satisfying both conditions. Using the contraction map $c_\lambda^+$ of $u_+$, we define
\[
H_B: \A^1_R \to G \text{ sending } a \mapsto \ell c_\lambda^+(a).
\]
Then $H_B(0_R)=\ell_R$ and we define $x'_R:=(\ell u)_R.x_R \in U(R)$ since its closed point $(\ell u)_\kappa.x_\kappa$ lies in $U$. The twisted morphism $H_{B,K}.F_K: \A_K^1 \to \hU$ is $\lambda$-equivariant. It takes $1_K$ to $x'_K$ and $0_K$ to $\ell.y_K$, so its image lies in $U$. Since $[U/\bT]$ is $\Theta$-reductive, there is a $\lambda$-equivariant morphism $F'_B: \A^1_R \to U$ extending $H_{B,K}.F_K$ and taking $1_R$ to $x'_R$. Twisting back gives a $\lambda$-equivariant morphism
\[
F_B:=H_B^{-1}.F'_B: \A^1_R \to X
\]
extending $F_K$ and has $F_B(0_\kappa)=H_B^{-1}(0_\kappa).F'_B(0_\kappa) \in \ell^{-1}.U \subseteq B.U$.

Let $B \in \BT$ vary. The resulting morphisms $F_B$ agree on the generic fibre $\A^1_K$, so they coincide everywhere by separatedness of $X$. Denote this common morphism by $F: \A^1_R \to X$. Then it takes values in $\hU$ on the generic fibre $\A_K^1$ and on $\mathbb{G}_{m,R}$, the latter by $\lambda$-equivariance and $F_B(1_R)=x_R$. Its value at the remaining point $0_\kappa$ lies in every $B.U$, hence in $\hU$. Then $F$ factors through $\hU \subseteq X$. This shows that $[\hU/\bT]$ is $\Theta$-reductive.
\end{itemize}
Now we know that $\hU$ is a good $\bT$-set. Since $[\hU/\bT]$
is locally reductive by \Cref{cor:quotient-good-T}, saturation
of $[U/\bT] \hookrightarrow [\hU/\bT]$ follows from $\Theta$-surjectivity \cite[Lem.~3.32]{AHLH23}. Thus it suffices
to show that any $\lambda$-limit $y$ of a geometric point $x \in U$ in $\hU$ lies in $U$ \cite[Prop.~2.11 and Rmk.~3.26]{AHLH23}. For this we work over an algebraically closed field $K/k$. The loci
\[
A_x=\{\ell \in \ZG_K: \ell.x \in U_K\} \text{ and } A_y=\{\ell \in \ZG_K: \ell.y \in U_K\}
\]
are non-empty open subsets in the irreducible group $\ZG_K$. Indeed, $1_G \in A_x$, and $A_y$ is non-empty by \Cref{lem:fixed}. For $\ell \in A_x$, the $\lambda$-orbit of $\ell.x$ lies in $U_K$ and has limit $\ell.y$ in $\hU_K$, since
$\ell$ commutes with $\lambda$. By separatedness, this orbit
extends to $\A^1$ in $U_K$ precisely when $\ell.y$ lies in
$U_K$. Under the morphism $A_x \to U$ sending $\ell \mapsto \ell.x$, the inverse image of the closed immersion $\ev: U_\lambda^+ \hookrightarrow U$ (since $[U/\bT]$ is $\Theta$-reductive) is $A_x \cap A_y$. It is therefore a non-empty open and closed subset of $A_x$, so $A_x \subseteq A_y$. Evaluating at $1_G$ gives $y \in U(K)$. This proves saturation.
\end{proof}
There is another sufficient condition guaranteeing that $U=\hU$.
\begin{lemma}\label{lem:proper-maximal}
Let $\Bbbk$ be a field, and let $H$ be an affine algebraic group over $\Bbbk$ acting on an algebraic space $Z$ over $\Bbbk$. Let $O \subseteq V \subseteq Z$ be good $H$-sets, with $O$ dense and $H$-saturated in $V$. If $O/H$ is proper, then $O=V$. In particular, any dense good $H$-set of $Z$ with proper $H$-quotient is maximal.
\end{lemma}

\begin{proof}
Let $q: V \to V/H$ be the good $H$-quotient. Saturation identifies $O/H$ with the open subspace $q(O)$ of $V/H$. The open immersion $O/H \hookrightarrow V/H$ is proper because its source is proper and its target is separated. Hence $q(O)$ is closed, so $O=q^{-1}(q(O))$ is closed in $V$. Density gives $O=V$. The maximality assertion follows by applying this to any good $H$-set containing $O$ as an $H$-saturated open.
\end{proof}

\begin{corollary}\label{cor:U=hU}
Let $U \subseteq X$ be a good $\bT$-set. If $U/\bT$ is proper, then $U=\hU$.
\end{corollary}

\begin{proof}
By \Cref{thm:envelope}, $\hU$ is a good $\bT$-set and $U$ is
$\bT$-saturated in $\hU$. By \Cref{lem:proper-maximal}, it
suffices to show that $U$ is dense in $\hU$.

Fix $B \in \BT$. For any geometric point $u \in U$, the inverse image of $U$ under the $B$-orbit map $B_K \to X$ of $u$ is a non-empty open subset of $B_K$ and $B_K$ is irreducible. It is therefore dense, so the orbit map has image in
$\overline{U}$. Thus
\[
U \subseteq \hU \subseteq B.U \subseteq \overline{U},
\]
where the closure is taken in $X$. This proves the required density.
\end{proof}
\section{Main result and proof}\label{sec:statements}

\subsection{Openness}
\begin{proposition}\label{prop:open}
Let $U \subseteq X$ be an open subset satisfying $U=\hU$. Then its $G$-invariant part $W(U)$ is open in $X$.
\end{proposition}
\begin{proof}
For each $B \in \BT$, let $C_B:=X \setminus B.U$ with its reduced induced closed subspace structure. It is $B$-invariant. Since $U=\hU$, we have
\begin{align*}
X \setminus W(U) = G.(X \setminus U) = G.(X \setminus \hU) = G.\left( X \setminus \bigcap_{B \in \BT} B.U \right) 
=G.\bigcup_{B \in \BT} C_B = \bigcup_{B \in \BT} G.C_B.
\end{align*}
Since $\BT$ is finite, it suffices to show each $G.C_B$ is closed in $X$. Indeed, for each $B \in \BT$, the composition
\[
G \times^B C_B \hookrightarrow G \times^B X \xrightarrow{\sim}G/B \times X \xrightarrow{\pr_2} X \text{ sending } [g,c]\mapsto g.c,
\]
is projective: the first arrow is a closed immersion, the middle isomorphism sends $[g,x]$ to $(gB,g.x)$, and the second projection is projective as $G/B$ is. Its image $G.C_B$ is therefore closed in $X$.
\end{proof}
By \Cref{thm:envelope}, a $\bT$-maximal good $\bT$-set satisfies the weaker hypothesis $U=\hU$ of \Cref{prop:open}. The following example shows that openness can fail without this hypothesis, even for an $N_G(\bT)$-invariant good $\bT$-set.
\begin{example}
Let $G=\SL_2$ act on $X=G \times \A^1_x$ by left translation on the first factor, and let $\bT$ be the diagonal torus. The function
\[
f: G \to \A^1 \text{ sending } 
\begin{pmatrix}
a & b \\
c & d
\end{pmatrix}
\mapsto abcd
\]
is $N_G(\bT)$-invariant. Thus $U:=D(1-xf) \subseteq X$ is an $N_G(\bT)$-invariant affine open and hence a good $\bT$-set.

The function $f$ is surjective as
\[
f \begin{pmatrix} 1 & 1 \\ t & 1+t \end{pmatrix} = t(1+t).
\]
Thus, every $G$-orbit $G \times \{x\}$ in $X$ with $x \neq 0$ contains a point satisfying $f(g)=x^{-1}$, hence lying outside $U$. As $G \times \{0\} \subseteq U$, we obtain $W(U)=G \times \{0\}$, which is not open in $X$.

In contrast, we have $\hU=X$. Let $B_+$ be the upper triangular Borel. For $g=\begin{pmatrix} a & b \\ c & d \end{pmatrix}$, we have
\[
f\left( \begin{pmatrix} 1 & t \\ 0 & 1 \end{pmatrix} g \right)
=cd(a+tc)(b+td).
\]
If $cd=0$, then $(g,x) \in U$ for every $x$. If $cd \neq 0$, the polynomial is non-constant, so the upper unipotent orbit of $(g,x)$ meets $U$. Hence $B_+.U=X$. The analogous argument gives $B_-.U=X$. These are the two Borels containing
$\bT$, so
\[
U \subsetneq \hU=(B_+.U) \cap (B_-.U)=X.
\]
\end{example}

\subsection{Existence and Separatedness}
\begin{proposition}\label{prop:E-and-S}
Let $U \subseteq X$ be an $N_G(\bT)$-invariant open subset satisfying $U=\hU$ and admitting a good $\bT$-quotient $U \to U/\bT$. Then its $G$-invariant part $W(U)$ is $\bT$-saturated in $U$, and $[W(U)/G]$ is $\Theta$-reductive. If $U/\bT$ is separated, then $[W(U)/G]$ is $S$-complete.
\end{proposition}
\begin{proof}
By \Cref{prop:open}, the $G$-invariant part $W(U)$ of $U$ is open in $X$. Fix a Borel $B \in \BT$ and let $C_B:=X \setminus B.U$. Since $C_B$ is $\bT$-invariant, for every $n \in N_G(\bT)$, the translate $n.C_B$ depends only on the class of $n$ in $W$. Moreover,
\[
n.C_B=X \setminus n.(B.U)=X \setminus (nBn^{-1}).U.
\]
The subgroups $nBn^{-1}$ exhaust $\BT$ as $n$ runs over $N_G(\bT)$, so we have
\begin{align*}
X \setminus U &= X \setminus \hU = X \setminus \bigcap_{B' \in \BT} B'.U = X \setminus \bigcap_{n \in N_G(\bT)} (nBn^{-1}).U = \bigcup_{n \in N_G(\bT)} X \setminus (nBn^{-1}).U \\
&= \bigcup_{n \in N_G(\bT)} n.C_B = \bigcup_{w \in W} w.C_B 
\end{align*}
and hence
\[
W(U) = X \setminus G.(X \setminus U) = X \setminus G. \left( \bigcup_{w \in W} w.C_B \right) = X \setminus G.C_B.
\]
To show the open immersion $[W(U)/\bT] \hookrightarrow [U/\bT]$ is saturated, as before it suffices to show, for any algebraically closed field $K/k$, and any $x \in W(U)(K)$ with $y=\lim_{a \to 0} \lambda(a).x \in U(K)$, we have $y \in W(U)(K)$. Note that $\ell.x \in U$ for any $\ell \in \ZG$. The non-empty subset $\{\ell \in \ZG: \ell.y \in U\}$ is open and also closed in $\ZG$, by pulling back the closed immersion $\ev: U^+_\lambda \hookrightarrow U$ along the morphism given by $\ell \mapsto \ell.x$. Therefore we have $\ZG.y \subseteq U$.

Recall the projective morphism
\[
G \times^B C_B \hookrightarrow G \times^B X \simeq G/B \times X \xrightarrow{\pr_2} X \text{ sending } [g,c] \mapsto g.c.
\]
Its fiber over $y \in X(K)$ is the closed subscheme $F_y:=(G \times^B C_B) \times_{X,y} \Spec K \subseteq (G/B)_K$ with
\[
F_y(K)=\{gB: g^{-1}.y \in C_B\}.
\]
If $y \notin W(U)=X \setminus G.C_B$, this fiber is non-empty. Since $y$ is $\lambda$-fixed, we have
\[
(\lambda(a)g)^{-1}.y=g^{-1}\lambda(a)^{-1}.y=g^{-1}.y,
\]
so $F_y$ is $\lambda$-invariant. Since $F_y$ is projective, it must contain a $\lambda$-fixed point. Write such a point as $\ell n B$ by \Cref{lem:fixed-point}. Then $n^{-1}\ell^{-1}y \in C_B$, so $\ell^{-1}y \in n.C_B$. But $n.C_B \cap U = \varnothing$, contradicting $\ZG.y \subseteq U$. Thus $y \in W(U)$.

Since $U$ admits a (resp., separated) good $\bT$-quotient, $[U/\bT]$ admits a (resp., separated) good moduli space by \Cref{lem:good-quotient-adequate} and \Cref{cor:quotient-good-T}. Since $[W(U)/\bT] \subseteq [U/\bT]$ is saturated, it admits a (resp., separated) good moduli space by \cite[Rmk.~6.2]{Alper13}. In particular $[W(U)/\bT]$ is $\Theta$-reductive (resp., S-complete) by \cite[Thm.~4.1]{AHLH23} (resp., \cite[Thm.~5.4]{AHLH23}). That $[W(U)/G]$ is $\Theta$-reductive (resp., S-complete), which is the last assertion, follows from the lemma below.
\end{proof}
\begin{lemma}\label{lem:torus-to-group}
Let $Z$ be a separated algebraic space of finite type over $k$ with a $G$-action. Then $[Z/\bT]$ is $\Theta$-reductive (resp., $S$-complete) if and only if $[Z/G]$ is $\Theta$-reductive (resp., $S$-complete).
\end{lemma}
The classical reduction theorem, passing from a maximal torus to the whole group for an open subset that is already 
$G$-invariant, was established in \cite[Cor.~5.2]{MR1099443}. We include a short valuative proof in the more general ambient spaces considered here.
\begin{proof}
The if part is easy. The natural morphism $[Z/\bT] \to [Z/G]$ is affine as a $G/\bT$-torsor, and affine morphisms are both $\Theta$-reductive and $S$-complete by \cite[Props. 3.21 (1) and 3.44 (1)]{AHLH23}. Since both properties are stable under composition, either property for $[Z/G]$ implies the corresponding property for $[Z/\bT]$.

For the only if part. Suppose first that $[Z/\bT]$ is $\Theta$-reductive. By \cite[Prop. 3.13]{AHLH23}, the evaluation map $\ev: Z^+_\lambda \to Z$ is proper for every cocharacter $\lambda:\Gm \to \bT$. Every cocharacter of $G$ is conjugate to one of $\bT$, and translation on $Z$ identifies the corresponding attractors and evaluation maps. Thus all evaluation maps for cocharacters of $G$ are proper, proving $\Theta$-reductivity of $[Z/G]$ by the same criterion.

Now suppose that $[Z/\bT]$ is $S$-complete. Since $Z$ is separated and $G$ is affine, $[Z/G]$ has affine
diagonal. By \cite[Prop. 3.41 (2)]{AHLH23}, it suffices to fill an S-testing morphism $h^\circ: \STR^\circ \to [Z/G]$ after replacing $R$ by its strict henselization. In this case, the two $G$-torsors corresponding to $h^\circ$ are trivial, so the S-testing morphism is represented by
\[
x_R, y_R \in Z(R) \text{ such that } y_K=g.x_K \text{ for some } g \in G(K).
\]
Cartan decomposition (\cite[Thm.~4.1, Rmks~4.2 and~3.5]{Cartan-decomp}) gives
\[
g=a\lambda(\pi)b \text{ for some } a,b \in G(R) \text{ and cocharacter } \lambda: \Gm \to \bT.
\]
Let $x'_R:=b.x_R$ and $y'_R:=a^{-1}.y_R$. Then $y'_K=\lambda(\pi).x'_K$. These data define an S-testing morphism $h_\bT^\circ: \STR^\circ \to [Z/\bT]$, and its composition with $[Z/\bT] \to [Z/G]$ is identified with $h^\circ$.

By $S$-completeness, $h_\bT^\circ$ extends to $\STR$. Composing this extension with $[Z/\bT]\to[Z/G]$ gives the
required filling after extension of DVRs. \cite[Prop.~3.41 (2)]{AHLH23} then gives a unique filling over the original $R$, proving $S$-completeness of $[Z/G]$.
\end{proof} 
In characteristic zero, the existence of a separated good moduli space is equivalent to $\Theta$-reductivity and S-completeness \cite[Thm.~A]{AHLH23}. Therefore, \Cref{prop:open} and \Cref{prop:E-and-S} imply the following.
\begin{corollary}\label{cor:separated}
Suppose $\charr(k)=0$. For every $N_G(\bT)$-invariant, maximal good $\bT$-set $U \subseteq X$, its $G$-invariant part $W(U)$ is open in $X$, and is also a good $\bT$-subset.
\end{corollary}
\begin{remark}
\Cref{cor:separated} also holds if $G$ is a smooth affine group with the identity component $G^\circ$ being reductive, and $\bT \subseteq G^\circ$ is a maximal torus. 
\end{remark}
\subsection{Properness}
\begin{proposition}\label{prop:proper-quotient}
Let $U \subseteq X$ be an $N_G(\bT)$-invariant open subset admitting a good $\bT$-quotient $q: U \to U/\bT$ with $U/\bT$ proper. Then $W(U)$ is open in $X$, and $[W(U)/G]$ satisfies the existence part of the valuative criterion for properness.
\end{proposition}
By \Cref{lem:proper-maximal}, $U=\hU$, so $W(U)$ is open in $X$ by \Cref{prop:open}. It remains to prove the existence part of the valuative criterion for properness. 

Fix a Borel $B \in \BT$, and let $n:=\dim(G/B)$. Define
\[
\Delta:=c_n^{\bT}(\mathfrak{g}/\mathfrak{b}) \in A_{\bT}^n(\Spec k)_{\bQ} \text{ and } e:=c_{2n}^{\bT}(\mathfrak{g}/\mathfrak{t})=(-1)^n\Delta^2,
\]
where $A_{\bT}^*(-)_{\bQ}$ denotes the $\bT$-equivariant operational Chow ring \cite[\S2.6]{EG}. The Lie algebras carry their adjoint $\bT$-actions. Throughout this section Chow groups all have rational coefficients.

\begin{lemma}\label{lem:boundary-all}
Suppose $U$ is $N_G(\bT)$-invariant and $U=\hU$. Then $\Delta$ vanishes in $A_{\bT}^n(D)_{\bQ}$, where $D:=(U \setminus W(U))_{\red}$.
\end{lemma}

\begin{proof}
Let $C_B:=(X \setminus B.U)_{\red}$. As before, the assumptions give
\[
X \setminus U = \bigcup_{w \in W} w.C_B \text{ and } X \setminus W(U)=G.C_B.
\]
Consider the incidence space
\[
I_D:=\{(gB,x) \in G/B \times D: g^{-1}.x \in C_B\}.
\]
Since $C_B$ is closed in $X$ and $B$-invariant, $I_D$ is closed in $G/B \times D$. As $G/B$ is projective, the second projection $\pi: I_D \to D$ is projective. It is surjective because $D \subseteq G.C_B$. The first projection $\rho: I_D \to G/B$ is $\bT$-equivariant for the $\bT$-action $t.(gB,x)=(tgB,t.x)$. Its image contains no $\bT$-fixed flag. Indeed, every such flag is of the form $nB$ with $n \in N_G(\bT)$. If $(nB,x) \in I_D$, the incidence condition gives $n^{-1}.x \in C$, whereas $x \in U$ and normalizer invariance give $n^{-1}.x \in U$, contradicting
$C_B \cap U=\varnothing$. Thus $\rho$ factors through $(G/B)\setminus (G/B)^{\bT}$. Thus $\pi^*\Delta=0$ by \cite[Lem.~1.3.2]{Maddock}.

For every $\bT$-equivariant morphism $Y \to D$, the base change $\pi_Y: I_D \times_D Y \to Y$ is projective and surjective. We claim that its pushforward on rational equivariant Chow groups is surjective. Choose a $\bT$-representation $V$ and an $\bT$-invariant open subset $E \subseteq V$ on which $\bT$ acts freely, with complement of sufficiently large codimension for the Chow degree under consideration. The induced morphism of geometric $\bT$-quotients
\[
\left( (I_D \times_DY) \times E \right)/\bT \to (Y \times E)/\bT
\]
is proper (this is in fact projective, though we do not need this here) and surjective. Its pushforward on ordinary rational
Chow groups is therefore surjective: each integral cycle admits a generically finite lift, whose degree can be divided out. These groups compute the corresponding equivariant Chow groups \cite[\S 2.2]{EG}, giving a surjection
\[
(\pi_Y)_*: A_*^{\bT}(I_D \times_D Y)_{\bQ} \twoheadrightarrow A_*^{\bT}(Y)_{\bQ}.
\]
For any $\alpha \in A_*^{\bT}(Y)_{\bQ}$, choose $\beta \in A_*^{\bT}(I_D \times_D Y)_{\bQ}$ with $(\pi_Y)_*\beta=\alpha$. Since $\Delta$ pulls back to $0$ on $I_D$, the projection
formula gives
\[
\Delta \cap \alpha=(\pi_Y)_* \left( (\pi_Y)^*\Delta \cap \beta \right)=0.
\]
As this holds for every $\bT$-equivariant morphism $Y \to D$, we see that $\Delta$ vanishes operationally on $D$ \cite[\S 2.6]{EG}.
\end{proof}
For \Cref{prop:proper-quotient}, we first treat finite $\bT$-stabilizers by specializing an intersection number on $Q:=U/\bT$, then reduce the general case to this by coupling a projective component. 
\subsubsection{Finite stabilizers}\label{sec:proper-finite}
Assume that all $\bT$-stabilizers in $U$ are finite. In this case we shall prove the stronger assertion that $[W(U)/G]$ is proper. The intersection number used below vanishes on the boundary but is positive on the torus quotient of each generic $G$-orbit closure. Conservation of number will therefore force a specialization into $W(U)$.

In this case, $[U/\bT]$ has quasi-finite affine diagonal, so \cite[Thm.~8.3.2]{Alp14} implies that the good moduli space $[U/\bT] \to Q$ is a coarse moduli space, and is proper \cite[Thm.~1.1]{ConradKM}. Since $Q$ is proper, $[U/\bT]$ is proper, and the $\bT$-action on $U$ is proper.

The $G$-action on $W(U)$ is also proper, by Cartan decomposition. Indeed, let $R$ be a DVR with fraction field $K$ and uniformizer $\pi$. Given $x_R, y_R \in W(U)(R)$ and $y_K=g_K.x_K$, write
\[
g_K=a_R \lambda(\pi) b_R \text{ for some } a_R,b_R \in G(R) \text{ and cocharacter } \lambda: \Gm \to\bT.
\]
\cite[Thm.~4.1 and Rmk.~3.5]{Cartan-decomp}. Both $b_R.x_R$ and $a_R^{-1}.y_R$ lie in $U(R)$. Properness of the $\bT$-action forces $\lambda(\pi) \in \bT(R)$, so $\lambda=0$ and $g_K$ extends over $R$. Consequently, all $G$-orbits in $W(U)$ are closed and their stabilizers are finite. In particular, $[W(U)/G]$ is separated.

To use conservation of number over a DVR, we express the class
$\delta_Q \in A^n(Q)$, characterized by $q^*(\delta_Q)=\Delta|_U$, as a rational polynomial in the first Chern classes of line bundles on $Q$. Choose an integer $m>0$ divisible by the orders of all geometric $\bT$-stabilizers in $U$. For each character $\chi$ of $\bT$, the $m$-th power of the associated line bundle on $[U/\bT]$ has trivial stabilizer actions, hence descends to a line bundle $M_\chi$ on $Q$ \cite[Thm.~10.3]{Alper13}. Let $\Psi$ be the set of $\bT$-weights of $\mathfrak{g}/\mathfrak{b}$, and define
\[
\delta_Q:=m^{-n} \prod_{\chi \in \Psi} c_1(M_\chi) \text{ and } e_Q:=(-1)^n \delta_Q^2.
\]
Under the operational comparison of \cite[Thm.~4]{EG}, these pull back to $\Delta$ and $e$ respectively. The quotient $q$ is geometric, so every $\bT$-invariant open of $U$ is saturated. Applying \Cref{lem:boundary-all} and the same comparison on the reduced boundary gives
\begin{equation}\label{eq:proper-boundary}
\delta_Q|_{D_Q}=e_Q|_{D_Q}=0 \text{ with } D_Q:=(Q \setminus q(W(U)))_{\red}.
\end{equation}
The proof of \Cref{lem:boundary-all} remains valid after
every field extension $F/k$. Hence
\[
\delta_{Q,F}|_{D_{Q,F}} = e_{Q,F}|_{D_{Q,F}} = 0.
\]

We now verify the existence part of the valuative criterion for properness. Let $R$ be a DVR with fraction field $K$ and residue field $\kappa$, and let $\xi_K: \Spec K \to[W(U)/G]$ be a morphism. After a finite extension of $K$ and passage to a dominating DVR, we may assume that $\xi_K$ is represented by $x_K \in W(U)(K)$. Define
\[
O:=G_K.x_K \simeq G_K/H \text{ and } \cC:=\left( \overline{O}^{U_R} \right)_{\red},
\]
where $H:=\Stab_{G_K}(x_K)$ is finite. Since $\cC$ is integral and dominates $\Spec R$, it is flat over $R$. The $\bT_R$-invariant closed subspace $\cC \subseteq U_R$ admits a good quotient, and the induced morphism
\[
\cQ:=\cC/\bT_R \hookrightarrow Q_R
\]
is a closed immersion \cite[Lem.~4.14]{Alper13}. Thus $\cQ$ is proper over $R$. It is also flat over $R$ \cite[Thm.~4.16 (ix)]{Alper13}, and formation of this quotient commutes with passage to the fibres \cite[Prop.~4.7 (i)]{Alper13}. Write
\[
Q_H:=\cQ_K,\ A_H:=O/\bT_K,\ \delta_H:=\delta_{Q,K}|_{Q_H}.
\]
Since $O$ is closed in $W(U)_K$, we have $\cC_K \cap W(U)_K=O$. Hence $A_H=Q_H \cap q_K(W(U)_K)$ is dense open in the integral proper space $Q_H$, of dimension $\dim G-\dim \bT=2n$, and $\delta_H|_{Q_H \setminus A_H}=0$.

It remains to prove
\[
\deg_K \left( e_{Q,K} \cap [Q_H] \right) = \int_{Q_H}(-1)^n \delta_H^2 > 0,
\]
where $\int$ denotes the degree of a zero-cycle. We compute this intersection number by comparison with a projective GIT reference.

Fix a $G$-equivariant closed immersion $G \hookrightarrow V$ into a finite-dimensional rational $G$-representation. Equip $\mathbb{P}(V \oplus k)$ with the induced $G$-action, trivial on the summand $k$, and $\cO(1)$ with its natural $G$-linearization. The image of $G \hookrightarrow V \hookrightarrow \mathbb{P}(V \oplus k)$ consists of GIT-stable points as it is closed in the $G$-invariant affine chart $V \simeq \{[v:1]: v \in V\} \subseteq \mathbb{P}(V \oplus k)$ and has trivial stabilizers. By \cite[Prop.~2.1.3]{Maddock}, the projective variety
\[
F_0:=\mathbb{P}(V \oplus k) \times (G/B)^{\dim \bT}
\]
admits an ample $G$-linearization $\cL_0$ such that $U_0:=F_0^{\sst}(\cL_0,\bT)=F_0^{\st}(\cL_0,\bT)$ and
\[
O_1:=G.\left( [1_G:1],B,\dots,B \right) \simeq G
\]
is $G$-invariant. Let $q_0: U_0 \to Q_0$ be its projective geometric $\bT$-quotient, and let
\[
A_1:=O_1/\bT \text{ and } Q_1:=\left(\overline{A_1}^{Q_0}\right)_{\red}.
\]
Define $\delta_1 \in A^n(Q_1)$ by the same construction as $\delta_Q$. In particular, it is a rational polynomial in the first Chern classes. Hilbert--Mumford criterion gives $W(U_0)=F_0^{\sst}(\cL_0,G)$; since $O_1$ is
closed there, $Q_1 \cap q_0(W(U_0))=A_1$. As $U_0=\widehat{U_0}$ by \Cref{lem:proper-maximal}, then \Cref{lem:boundary-all} gives $\delta_1|_{Q_1 \setminus A_1}=0$. Let $z_1 \in Q_0$ be the point represented by $O_1$. The pushforward of $[Q_1]$ to $Q_0$ lifts the degree-one point in the good $G$-quotient $W(U_0)/G$ represented by $O_1$: on $W(U_0)/\bT$ it restricts to $[A_1]$, and $[O_1/G]\simeq \Spec k$. Therefore
\begin{equation}\label{eq:proper-reference}
\int_{Q_1}(-1)^n \delta_1^2 = |W|,
\end{equation}
by \cite[Def.~1.2.1 and Ampl.~0.6]{Maddock}.

The finite morphism $O_1 \simeq G \to G/H \simeq O$ descends to a finite surjection $\varphi: A_1 \to A_H$, say of degree $d_H>0$. Let $P \subseteq Q_1 \times Q_H$ be its reduced graph closure, with projections $p_1, p_H$ of degrees $1,d_H$ respectively, and
\[
p_1^{-1}(A_1)=p_H^{-1}(A_H) \simeq A_1.
\]
Indeed, the graph is closed over $A_1$ by separatedness and over $A_H$ by finiteness. The classes $\alpha:=p_1^*\delta_1$ and $\beta:=p_H^*\delta_H$ agree on $A_1$ by functoriality of $\Delta$ and vanish on its complement $E_P:=(P \setminus A_1)_{\red}$. They commute, being rational polynomials in first Chern classes of line bundles. Localization gives $(\alpha-\beta) \cap [P]=i_*\eta$ for some $\eta \in \CH_n(E_P)$, where $i: E_P \hookrightarrow P$ is the closed immersion. Since $(\alpha+\beta)|_{E_P}=0$, the projection formula gives
\[
(\alpha^2-\beta^2) \cap [P]=0 \text{ and } \int_{Q_1} \delta_1^2=d_H \int_{Q_H} \delta_H^2.
\]
Together with \eqref{eq:proper-reference}, this proves
\begin{equation}\label{eq:proper-positive}
\deg(e_{Q,K} \cap [\cQ_K])=\dfrac{|W|}{d_H} > 0.
\end{equation}

We can now specialize. Since $e_Q$ is a rational polynomial in
Chern classes of line bundles, conservation of number (\cite[\S 10.2 and 20.2]{Fulton} and \cite[\S 6.1--6.2]{EG}) gives
\[
\deg \left( e_{Q,\kappa} \cap [\cQ_\kappa] \right) = \deg \left( e_{Q,K} \cap [\cQ_K] \right) > 0.
\]
Since $W(U)$ is $\bT$-saturated in $U$, we have $q^{-1}(q(W(U)))=W(U)$. Thus, if $\cC_\kappa \cap W(U)_\kappa=\varnothing$, then $q(\cC_\kappa)$ is disjoint from $q(W(U)_\kappa)$. Since $\cC_\kappa \to \cQ_\kappa$ is surjective, this gives
\[
|\cQ_\kappa| = q_\kappa(|\cC_\kappa|) \subseteq |D_{Q,\kappa}|.
\]
Then \eqref{eq:proper-boundary} gives $e_{Q,\kappa} \cap [Y]=0$ for every integral component $Y$ of $\cQ_\kappa$. Hence $e_{Q,\kappa} \cap [\cQ_\kappa]=0$, contradicting the positivity of its degree.

Choose a point of $\cC_\kappa \cap W(U)_\kappa$. Its image in $|[W(U)/G]_R|$ lies in the closure of the point defined by $\xi_K$, since $O$ is dense in $\cC$ and maps to that point.
Applying \cite[\href{https://stacks.math.columbia.edu/tag/0CL2}{Tag~0CL2}]{sp} to the quasi-compact morphism
$\xi_K: \Spec K \to [W(U)/G]_R$ gives a valuation ring $S$
dominating $R$ and a morphism $\Spec S \to [W(U)/G]_R$ extending $\xi_K$ after the induced fraction field extension.
Since $[W(U)/G]$ is separated and of finite type, the noetherian valuative criterion \cite[\href{https://stacks.math.columbia.edu/tag/0CQM}{Tag~0CQM}]{sp} makes it proper.

\subsubsection{Arbitrary stabilizers}\label{sec:proper-arbitrary}
In general, we add a projective component whose linearization excludes positive-dimensional $\bT$-stabilizers from the relative semistable locus, while retaining a lift of every generic object in $[W(U)/G]$. Use the projective $G$-variety $F_0$ and ample $G$-linearization $\cL_0$ constructed above, which depend only on $G$, and let $F:=F_0 \times G/B$.

Only finitely many subtori $S:=\left( \Stab_{\bT}(u,f)_{\red} \right)^\circ$ occur on $U \times F$. Let
\[
\cL(\chi):=G \times^B k_{-\chi} \text{ and } \cL_a:=\cL_0^{\otimes a} \boxtimes \cL(\chi).
\]
For each possible subtorus $S$ and each connected component $C \subseteq F^S$, the $S$-weight of $\cL_a$ at $C$ is
\[
a\eta_C-(w_C\chi)|_S.
\]
Here $\eta_C \in X^*(S)$ is the weight of $\cL_0$ on the corresponding component of $F_0^S$, and $w_C \in W$ labels a $\bT$-fixed flag in the component of $(G/B)^S$ containing the projection of $C$ \cite[Lem.~2.1.1]{Maddock}. Both $\eta_C$ and $w_C$ are independent of $a$. By the choice of $\chi$, we have $(w_C\chi)|_S \neq 0$, so each such weight vanishes for at most one integer $a$. Since there are only finitely many pairs $(S,C)$, we may choose $a \gg 0$ so that all these weights are non-zero and $F^{\st}(\cL_a,G) \neq \varnothing$
\cite[Proof of Lem.~2.1.2]{Maddock}.

Relative $\bT$-GIT for $\cL_a$ gives an $N_G(\bT)$-invariant open subset $U' \subseteq U \times F$ and a good $\bT$-quotient $q': U'\to Q'$ with $Q' \to Q$ projective, hence $Q'$ proper. Every $\bT$-stabilizer in $U'$ is finite. Indeed, suppose that the stabilizer of $p \in U'$ has positive dimension. Its reduced identity component is then one of the subtori $S$ considered above. Relative $\bT$-semistability provides a $\bT$-invariant section $\sigma$ of $\cL_a^{\otimes b}$ for some $b>0$, with $\sigma(p) \neq 0$. Since $S$ fixes $p$, the value $\sigma(p)$ is non-zero and $S$-invariant in the fibre, forcing
\[
b \left( a\eta_C-(w_C\chi)|_S \right)=0 \text{ in } X^*(S),
\]
where $C$ is the component of $F^S$ containing the $F$-coordinate of $p$. As $X^*(S)$ is torsion-free, this contradicts the choice of $a$. The finite-stabilizer case therefore makes $[W(U')/G]$ proper.

Pulling back $G$-invariant sections from $F$ gives $U \times F^{\st}(\cL_a,G) \subseteq U'$. Together with $U' \subseteq U \times F$, this implies
\[
W(U) \times F^{\st}(\cL_a,G) \subseteq W(U') \subseteq W(U) \times F.
\]
Projection therefore induces a morphism $r: [W(U')/G] \to [W(U)/G]$. Choose $f_0 \in F^{\st}(\cL_a,G)$. Let $R$ be a valuation ring with fraction field $K$, and let $\xi_K: \Spec K \to[W(U)/G]$ be a morphism. After replacing $K$ by a finite extension and $R$ by a dominating valuation ring, we may trivialize the associated $G$-torsor and represent $\xi_K$ by $x_K \in W(U)(K)$. The first inclusion then gives
\[
(x_K,f_0) \in W(U')(K),
\]
hence a lift of $\xi_K$ to $[W(U')/G]$. Since $[W(U')/G]$ is proper, this lift extends after a further dominating extension of valuation rings. Composing with $r$ gives the required extension of $\xi_K$.

\begin{corollary}\label{cor:proper}
Suppose $\charr(k)=0$. Let $U \subseteq X$ be an $N_G(\bT)$-invariant open subset admitting a good $\bT$-quotient $q: U \to U/\bT$ with $U/\bT$ proper. Then its $G$-invariant part $W(U)$ is open in $X$, and admits a good $G$-quotient $W(U) \to W(U)/G$ with $W(U)/G$ proper.
\end{corollary}

\subsection{Counterexample}

In a parenthetical strengthening of \cite[Conj.~12.1]{MR1925829}, Bia{\l}ynicki-Birula asks whether $W(U)$ is either empty or $G$-maximal whenever $X$ is a normal proper variety and $U$ is an $N_G(\bT)$-invariant, $\bT$-maximal good $\bT$-set. The following example disproves this strengthening even for smooth projective $X$.
\begin{proposition}\label{prop:counterexample}
Over $\mathbb{C}$, there exist a connected reductive group $G$ with maximal torus $\bT$, an irreducible smooth projective $G$-variety $X$, and an $N_G(\bT)$-invariant, $\bT$-maximal good $\bT$-set $U \subseteq X$ such that $W(U)$ is non-empty but is not $G$-maximal.
\end{proposition}

\begin{proof}
Let $V=\mathbb{C}^3$ with basis $x_1,x_2,x_3$, let $G=\SL(V)$,
and let $\bT$ be the diagonal torus. Let
\[
X=\mathbb{P} \left( \mathbb{C} \oplus \Sym^3 V \right) \simeq \mathbb{P}^{10},
\]
where $G$ acts trivially on the first summand. Write points of $X$ as $[z:f]$, with $f$ a cubic polynomial on $V^\vee$. For each $i=1,2,3$, let
\[
\mathcal{M}_i=\{x_i^3\} \cup \{x_i^2x_j: j\neq i\},
\]
and let $Z_i \subseteq X$ be the projective linear subspace defined by the vanishing of the coefficients of the monomials in $\mathcal{M}_i$. In particular, $Z_i \simeq \mathbb{P}^7$. Set 
\[
U:=X \setminus \bigcup_{i=1}^3 Z_i.
\]
The normalizer permutes the $Z_i$, so $U$ is $N_G(\bT)$-invariant.

The $\bT$-action on $U$ is proper. Indeed, let $R$ be a DVR over $\mathbb{C}$ with uniformizer $\pi$ and fraction field $K$, and suppose $p_R, q_R \in U(R)$ satisfy $q_K=t_K.p_K$ for $t_K \in \bT(K)$. After absorbing an element of $\bT(R)$ into $q_R$ and relabelling the indices, write
\[
t_K=\diag \left( \pi^{r_1},\pi^{r_2},\pi^{r_3} \right) \text{ with } r_1 \leq r_2 \leq r_3 \text{ and } r_1+r_2+r_3=0.
\]
Choose homogeneous coordinates $(a_\alpha)$ and $(b_\alpha)$
over $R$ for $p_R$ and $q_R$, each with at least one unit entry. Then we have
$b_\alpha=\pi^{w_\alpha-m}a_\alpha$ up to a common unit, where
$w_\alpha$ is the corresponding weight and $m\in\mathbb Z$.
A unit coefficient of $p_R$ in $\mathcal M_1$ gives
$m\le 2r_1+r_3$, the largest weight in $\mathcal M_1$.
A unit coefficient of $q_R$ in $\mathcal M_3$ gives
$m\ge 2r_3+r_1$, the smallest weight in $\mathcal M_3$.
Thus
\[
 2r_3+r_1\le m\le 2r_1+r_3,
\]
so $r_1=r_2=r_3=0$, since $r_1+r_2+r_3=0$. Hence $t_K$ extends
over $R$, and the relation extends by separatedness of $X$.
The valuative criterion gives properness of the action.
Thus $U$ admits a separated geometric $\bT$-quotient \cite[Thms.~8.2.2 and~8.3.1]{MR1925829}.

Suppose $U$ is $\bT$-saturated in a strictly larger good $\bT$-set $U'$. Some $U' \cap Z_i$ is non-empty. Since $Z_i$ is irreducible, we can choose $[z:C+D] \in U' \cap Z_i$ with non-zero coefficients of both $x_ix_j^2$ and $x_ix_k^2$, where $\{i,j,k\}=\{1,2,3\}$. Here $C$ consists of the terms linear in $x_i$ and $D$ is independent of $x_i$. Over the DVR $R:=\mathbb{C}[[\pi]]$, the points
\[
p_R=[z: x_i^3+C+\pi^3D] \text{ and } q_R=[z: \pi^6x_i^3+C+D]
\]
have specializations in $U$ and $U' \setminus U$, respectively, and their generic points satisfy
\[
q_K=\lambda_i(\pi).p_K \text{ with } \lambda_i(t).x_j=
\begin{cases}
t^2x_j & \text{if } j=i, \\
t^{-1}x_j & \text{if } j \neq i,
\end{cases}
\]
where $\lambda_i: \Gm \to \bT$ is a cocharacter. Its weights on $x_i^3, C$ and $D$ are $6,0$ and $-3$, respectively. Since $V'/\bT$ is separated, the two specializations have the same image in $V'/\bT$, contradicting to the $\bT$-saturation of $U$. Thus $U$ is $\bT$-maximal.

The condition $[z:f] \in U$ is equivalent to $\nabla f(e_i)\neq 0$ at each coordinate point $e_i$ of $\mathbb P(V^\vee)$.
By transitivity of the $G$-action on $\mathbb{P}(V^\vee)$, it follows that 
\[
W(U)=D_+(\Delta)=\{[z:f]: \Delta(f) \neq 0\}
\]
where $\Delta$ is the ternary cubic discriminant. This open is non-empty, for example it contains $[0:x_1^3+x_2^3+x_3^3]$. Since $\Delta$ is a homogeneous $G$-invariant, $D_+(\Delta)$ is the inverse image of the corresponding standard open in the projective GIT quotient
of $X^{\mathrm{ss}}(\mathcal O_X(1),G)$
\cite[Thm.~1.10]{GIT}. Finally, the $G$-invariant coordinate $z$ makes $[1:0]$ semistable, while $\Delta$ vanishes there. Hence $W(U)$ is a strict $G$-saturated open subset of the semistable locus, so it is not $G$-maximal.
\end{proof}

Nevertheless, there are two cases where the $G$-invariant part $W(U)$ is $G$-maximal.
\begin{corollary}\label{cor:proper-maximal}
Suppose $\charr(k)=0$ and $X$ is irreducible. Let $U \subseteq X$ be an $N_G(\bT)$-invariant open subset admitting
a good $\bT$-quotient $U \to U/\bT$ with $U/\bT$ proper. If $W(U) \neq \varnothing$, then $W(U)$ is $G$-maximal.
\end{corollary}

\begin{proof}
By \Cref{cor:proper}, $W(U)$ is a good $G$-set and $W(U)/G$ is proper, and the conclusion follows from \Cref{lem:proper-maximal}.
\end{proof}

A character linearization on an affine $G$-scheme gives a maximality criterion that also applies when the torus quotient is non-proper.

\begin{proposition}\label{prop:affine-character-maximal}
Suppose $\charr(k)=0$ and $X=\Spec A$ is an irreducible affine scheme over $k$. Fix a character $\chi: G \to \Gm$, and let
\[
U=X^{\sst}(\chi|_{\bT},\bT).
\]
If $U \neq \varnothing$, then it is an $N_G(\bT)$-invariant, $\bT$-maximal good $\bT$-set. If $W(U) \neq \varnothing$, then it is a $G$-maximal good $G$-set.
\end{proposition}

\begin{proof}
The restriction $\chi|_{\bT}$ is invariant under conjugation by $N_G(\bT)$, so $U$ is $N_G(\bT)$-invariant. The affine
Hilbert--Mumford criterion gives that $W(U)=X^{\sst}(\chi,G)$.

For $H \in \{\bT,G\}$, let $\chi_H=\chi|_H, D_H=X^{\sst}(\chi_H,H)$, and $S_H=\Spec A^H$. If $D_H \neq \varnothing$, its good $H$-quotient
\[
M_H=D_H/H=\Proj\left(\bigoplus_{n\geq0}A_{n\chi_H}\right)
\]
is projective over $S_H$. Let $V \subseteq X$ be a good $H$-set containing $D_H$ as an $H$-saturated open. The $H$-invariant morphism $V \to S_H$ factors through $V/H$, so the induced open immersion $M_H \hookrightarrow V/H$ is a morphism over $S_H$. It is proper as $M_H$ is proper over $S_H$ and $V/H$ is separated over $S_H$. Its image is therefore both open and closed. Since $V$ is irreducible, so is $V/H$, and the non-empty image is all of $V/H$. Saturation gives $D_H=V$, proving maximality for both $H=\bT$ and $H=G$.
\end{proof}

\begin{example}
Let $G=\mathrm{GL}_2$ act on $X=\mathrm{Mat}_{2 \times 2} \times \A^1$ by left multiplication on the first factor and trivially on the second. Let $\bT$ be the diagonal torus and take $\chi=\det$. Then $U=X^{\sst}(\chi|_{\bT},\bT)$ consists of pairs whose matrix has two non-zero rows. The good $\bT$-quotient records the projective class of each row and the
second coordinate, so
\[
U/\bT\simeq\mathbb P^1\times\mathbb P^1\times\A^1.
\]
Every singular matrix can be moved by left multiplication to
one with a zero row, so $W(U)=\mathrm{GL}_2 \times \A^1$. Its
good $G$-quotient is the projection to $\A^1$. By \Cref{prop:affine-character-maximal}, $W(U)$ is $G$-maximal. Both $U/\bT$ and $W(U)/G$ are non-proper.
\end{example}

\subsection{Bonus: recovering good $G$-sets}\label{sec:normalizer-domains}

As a corollary, we can deduce that every good $G$-set can be recovered by taking the $G$-invariant part of a maximal $N_G(\bT)$-invariant good $\bT$-set and then passing to a $G$-saturated open subset. Here maximality is taken among $N_G(\bT)$-invariant good $\bT$-sets with respect to $\bT$-saturated inclusions.

\begin{corollary}\label{cor:normalizer-domains}
Suppose $\charr(k)=0$.
\begin{enumerate}[label=\textup{(\roman*)},leftmargin=*]
\item 
Every $N_G(\bT)$-invariant good $\bT$-set is a $\bT$-saturated open subset of a maximal $N_G(\bT)$-invariant good $\bT$-set.
\item 
Every maximal $N_G(\bT)$-invariant good $\bT$-set $U$ satisfies $U=\hU$. Consequently, its $G$-invariant part $W(U)$ is open in $X$, is $\bT$-saturated in $U$, and is a good $G$-set.
\item 
The good $G$-sets of $X$ are precisely the $G$-saturated open
subsets of the sets $W(U)$ in \textup{(ii)}.
\end{enumerate}
\end{corollary}

\begin{proof}
For \textup{(i)}, fix an $N_G(\bT)$-invariant good $\bT$-set $D$. Since $X$ is noetherian, there is a maximal $N_G(\bT)$-invariant good $\bT$-set $U$ containing $D$ as a $\bT$-saturated open. Saturated open inclusions compose, thus $U$ is maximal in the sense above.

For \textup{(ii)}, $N_G(\bT)$ permutes the Borels containing $\bT$, so $\hU$ is $N_G(\bT)$-invariant. By \Cref{thm:envelope}, it is a good $\bT$-set containing $U$ as a $\bT$-saturated open. Maximality gives $U=\hU$, and \Cref{cor:separated} gives the assertions about $W(U)$.

For \textup{(iii)}, let $V$ be a good $G$-set with good $G$-quotient $q: V \to V/G$. Since $q$ is affine and $\bT$-invariant, the relative Spec construction gives a good $\bT$-quotient
\[
V \to \Spec_{V/G} \bigl( (q_*\cO_V)^{\bT} \bigr)
\]
\cite[proof of Thm.~1.1]{AE12}. Its target is separated because it is affine over $V/G$. Thus $V$ is an $N_G(\bT)$-invariant good $\bT$-set. By \textup{(i)}, choose a maximal $N_G(\bT)$-invariant good $\bT$-set $U$ in which $V$ is $\bT$-saturated. Since $V$ is $G$-invariant, we have
$V \subseteq W(U) \subseteq U$. Both $V$ and $W(U)$ are
$\bT$-saturated in $U$, so $V$ is $\bT$-saturated in $W(U)$.

Suppose a geometric fibre $F$ of $W(U) \to W(U)/G$ meets both $V$ and its complement. Then $F$ is affine, and its unique closed $G$-orbit lies in the complement as the complement is closed and $G$-invariant in $F$. For a geometric point $x \in V \cap F$, the affine Hilbert--Mumford criterion applied to the reduced closure of $G.x$ gives a cocharacter with limit in that closed orbit \cite[Thm.~4.2]{Hausen2004}. Conjugating the cocharacter into $\bT$ gives a $\bT$-cocharacter limit in $W(U)$ of a $G$-translate of $x$ that lies outside $V$. This contradicts $\bT$-saturation, since the starting point and its limit belong to the same fibre of the good $\bT$-quotient. Hence $V$ is $G$-saturated in $W(U)$.

Conversely, every $G$-saturated open subset of $W(U)$ is a good $G$-set by restriction.
\end{proof}

\section{Application: Chow rings and intersection numbers}
\label{sec:chow-application}
In projective GIT, if $U$ is the $\bT$-semistable locus of an ample $G$-linearization, then $W(U)$ is the $G$-semistable locus, and Maddock's integration formula computes degrees on $W(U)/G$ from degrees on $U/\bT$ when torus stability and semistability coincide \cite[Thm.~1.1.4 and Ampl.~0.6]{Maddock}. Here we start with an $N_G(\bT)$-invariant good $\bT$-set $U$ with $U/\bT$ proper and free $\bT$-action. Using the finite-stabilizer case of \Cref{prop:proper-quotient}, we compute the Chow ring and intersection numbers of $W(U)/G$ from $U/\bT$ without assuming that $X$ or $U$ is projective. For the Alexander self-dual compactifications of $M_{0,m}$, these computations take place in the explicit Chow ring of the toric quotient $U/\bT$.

Throughout this section, Chow groups always have rational coefficients.

\begin{lemma}\label{lem:free-action}
Suppose $\charr(k)=0$. Let $U \subseteq X$ be a good $\bT$-set. If $\bT$ acts freely on $U$, then $G$ acts freely on $W(U)$.
\end{lemma}

\begin{proof}
Since $\bT$ acts freely, $[U/\bT]$ is an algebraic space. Let $x \in W(U)(K)$ be a geometric point. The stack $[G_K.x/\bT_K]$ is separated, being locally closed in $[U/\bT]_K$, so $[G_K.x/G_K] \simeq BG_x$ is separated by the Cartan decomposition criterion \cite[Ex.~8.3.4 (b)]{AlperModuli}. Thus $G_x$ is proper and affine, hence finite.

In characteristic zero, $G_x$ is reduced and every element of
$G_x(K)$ is semisimple. Such an element is conjugate into
$\bT_K$, where it fixes a point of $G_K.x \subseteq U_K$. Freeness of the $\bT$-action makes that element trivial. Thus every geometric stabilizer on $W(U)$ is trivial, as required.
\end{proof}

\begin{theorem}\label{thm:chow-application}
Suppose $\charr(k)=0$, and $X$ is smooth and irreducible. Let $U \subseteq X$ be an $N_G(\bT)$-invariant good $\bT$-set with $U/\bT$ proper and $W(U) \neq \varnothing$. Suppose $\bT$ acts freely on $U$. Fix a Borel $B \in \BT$ and let
\[
n=\dim(G/B),\ \Delta=c_n \bigl( U \times^{\bT}(\mathfrak{g}/\mathfrak{b}) \bigr),\ \cE=U \times^{\bT} (\mathfrak{g}/\mathfrak{t}),\ e=c_{2n}(\cE)=(-1)^n\Delta^2.
\]
Let $j: W(U)/\bT \hookrightarrow U/\bT$ be the open immersion and $p: W(U)/\bT \to W(U)/G$ be the natural projection. There is a surjective ring homomorphism 
\[
\kappa: \CH^*(U/\bT)^{W} \to \CH^*(W(U)/G)
\]
characterized by $p^*\kappa(a)=j^*a$, which induces an isomorphism
\begin{equation}\label{eq:chow-application}
\CH^*(W(U)/G) \simeq \dfrac{\CH^*(U/\bT)^{W}}{\{a \in \CH^*(U/\bT)^{W}: \Delta a=0\}}.
\end{equation}
For $\alpha \in \CH^{\mathrm{top}}(W(U)/G)$ and any lift $\widetilde{\alpha}$ under $\kappa$, one has
\begin{equation}\label{eq:integration-application}
\int_{W(U)/G} \alpha = \dfrac{1}{|W|} \int_{U/\bT} e \widetilde{\alpha}.
\end{equation}
\end{theorem}

\begin{proof}
By \Cref{cor:proper}, $W(U)$ is a good $G$-set with $W(U)/G$ proper, and $G$ acts freely on $W(U)$ by \Cref{lem:free-action}. The Weyl group $W$ acts on $U/\bT$. Pullback along $p$ identifies $\CH^*(W(U)/G)$ with $\CH^*(W(U)/\bT)^{W}$ \cite[Prop.~6 and \S 6]{EG}, so localization and Weyl averaging give $\kappa$. Its kernel is supported on the boundary $q(U \setminus W(U))$, and \eqref{eq:proper-boundary} gives $\Delta \ker \kappa=0$ by the projection formula.

Conversely, factor $p$ as $W(U)/\bT \xrightarrow{f} W(U)/B \xrightarrow{q} W(U)/G$. The affine bundle argument of \cite[proof of Prop.~3.3]{Krishna} gives an isomorphism $f^*$ on Chow groups \cite[\S 6]{EG}. Since $j^*\Delta=f^*c_n(T_q)$, the relation $\Delta a=0$ gives $c_n(T_q)q^*\kappa(a)=0$. The top tangent Chern class of $G/B$ has degree $|W|$ \cite[Thm.~3]{EGBott}. The projection formula therefore gives $|W|\kappa(a)=0$, proving \eqref{eq:chow-application}.

For a closed point $x \in W(U)/G$, the reduced closure $C_x$ of $p^{-1}(x)$ in $U/\bT$ gives a $W$-invariant lift $[C_x]$ of $[x]$. By the free case of \eqref{eq:proper-positive} on a constant trait through $x$, $\int_{U/\bT} e[C_x]=|W|$. Point classes generate $\CH^{\mathrm{top}}(W(U)/G)$, and $e=(-1)^n\Delta^2$ by pairing opposite roots. Thus $e$ annihilates
$\ker\kappa$, and \eqref{eq:integration-application} follows.
\end{proof}

\begin{corollary}\label{cor:chern-application}
Under the assumptions of \Cref{thm:chow-application}. Let $d=\dim W(U)/G$ and let $P \in \bQ[x_1,\dots,x_d]$ be a weighted homogeneous polynomial of degree $d$, with $x_i$ of weight $i$. Writing $P(c(V)):=P(c_1(V),\dots,c_d(V))$, we have
\begin{equation}\label{eq:chern-application}
\int_{W(U)/G} P(c(T_{W(U)/G}))
=\frac{1}{|W|}\int_{U/\bT} e\,P\bigl(c(T_{U/\bT}-\cE)\bigr).
\end{equation}
\end{corollary}

\begin{proof}
The relative tangent bundle of $p$ is $j^*\cE$, so the tangent
sequence gives $j^*(T_{U/\bT}-\cE)=p^*T_{W(U)/G}$ in $K$-theory. Both $T_{U/\bT}$ and $\cE$ are $W$-equivariant. Thus
$P(c(T_{U/\bT}-\cE))$ is a $W$-invariant lift of $P(c(T_{W(U)/G}))$ under
$\kappa$, and \eqref{eq:integration-application} gives the formula.
\end{proof}

Over $\mathbb{C}$, let $A$ be a simplicial complex on $[m]$, with $m \geq 4$, containing all singletons and satisfying
$I \in A$ if and only if $[m] \setminus I \notin A$. Let $G=\PGL_2$ act diagonally on $X=(\mathbb{P}^1)^m$, with the maximal torus $\bT=\Gm$ acting by scaling. For $x=(x_1,\dots,x_m) \in X$ and $z \in \mathbb{P}^1$, set
\[
I_z(x):=\{i\in[m]:x_i=z\}.
\]
and define
\[
U_A:=\{x \in X: I_0(x), I_\infty(x) \in A\} \subseteq X.
\]
Hence $W(U_A)=\{x \in X: I_z(x) \in A \text{ for all } z \in \mathbb{P}^1\}$. The good $G$-quotient $W(U_A)/G$ is the compactification studied by Nekrasov and Panina, who give a Chow presentation in terms of collision cycles \cite[Thms.~6 and~8]{NekrasovPanina}.

\begin{proposition}\label{prop:configuration-application}
The open subset $U_A \subseteq X$ is $N_G(\bT)$-invariant. The $\bT$-action on $U_A$ is free and the good $\bT$-quotient $U_A/\bT$ is smooth, proper and toric. Set
\begin{equation}\label{eq:configuration-ring}
R_A= \dfrac{\mathbb{Q}[t,h_1,\dots,h_m]}{\left( h_i(h_i+t),\ \prod_{i \in I} h_i,\ \prod_{i \in I} (h_i+t) : 1 \leq i \leq m,\ I \notin K \right)}.
\end{equation}
The involution $\sigma(t)=-t$ and $\sigma(h_i)=h_i+t$ gives
\[
\CH^*(U_A/\bT) \simeq R_A \text{ and } \CH^*(W(U_A)/G) \simeq R_A^\sigma/\{a \in R_A^\sigma: ta=0\}.
\]
For any $W$-invariant lift $\widetilde{\alpha}$ of a top-degree class $\alpha$ on $W(U_A)/G$, one has
\[
\int_{W(U_A)/G} \alpha = -\dfrac{1}{2} \int_{U_A/\bT}t^2 \widetilde{\alpha}.
\]
\end{proposition}

\begin{proof}
The Weyl involution exchanges $0$ and $\infty$. The charts of $U_A$ allow $0$ only at indices in $I$ and $\infty$ only at indices in $J$, for disjoint faces $I, J \in A$. By self-duality, $I \cup J \neq [m]$. Setting a remaining coordinate equal to $1$ trivializes the torus action on the chart. The quotient charts glue along faces and give the cones
\[
\mathrm{cone} \left( \{\bar{e}_i: i \in I\} \cup \{-\bar{e}_j: j \in J\} \right) \text{ in } \mathbb{Z}^m/\mathbb{Z}(1,\dots,1).
\]
These form the complete Bier fan \cite[Thm.~2 and Prop.~4]{JevticZivaljevic}. The ray generators extend to a lattice basis on each cone, so $U_A/\bT$ is smooth and proper. The quotient map is a $\bT$-torsor, hence a good quotient.

Let $d_i^0, d_i^\infty$ be the toric divisor classes for $x_i=0$ and $x_i=\infty$. The toric Chow presentation \cite[Thm.~10.8]{Danilov} specializes to the face ring of the Bier sphere with the character relations imposed \cite[\S2]{GrujicLimonchenko}. The linear relations make $d_i^\infty-d_i^0=t$ independent of $i$, and the non-faces give the
relations in \eqref{eq:configuration-ring} with $h_i=d_i^0$.
The Weyl involution exchanges $d_i^0$ and $d_i^\infty$. The
weight-one rational function $x_i$ identifies their difference
with the character class, up to sign. Thus the roots give $\pm t$ and \Cref{thm:chow-application} applies with $\Delta=\pm t$ and $e=-t^2$.
\end{proof}

\begin{example}\label{prop:nonprojective-application}
Let $A$ consist of all subsets of $[6]$ of size at most two and the ten triples
\[
123,\ 125,\ 126,\ 134,\ 136,\ 145,\ 146,\ 156,\ 246,\ 356,
\]
where $123$ denotes $\{1,2,3\}$. Exactly one triple in each
complementary pair belongs to $A$. The map to the equal-weight GIT quotient contracts the ten triple-collision curves, giving a small resolution of the Segre cubic \cite{Finkelnberg}.

Both $W(U_A)/G$ and $U_A/\bT$ are non-projective. Indeed, the pair-collision divisors $D_{ij}$ generate $\CH^1(W(U_A)/G)$
\cite[Thm.~8]{NekrasovPanina}. For an allowed triple $I$, write $C_I \simeq \mathbb{P}^1$ for its collision curve. The collision product rules and the four-term relation give
\[
\deg(D_{ij}|_{C_I})=1-|I \cap \{i,j\}|
\]
\cite[Prop.~2 and Lems.~1--2]{NekrasovPanina}. Each label occurs twice among $123,145,246,356$, so the sum of these
four curves pairs trivially with every divisor. This rules out an ample line bundle on $W(U_A)/G$. By \cite[Cor.~5.5]{Hausen2004}, projectivity of $U_A/\bT$ would imply projectivity of $W(U_A)/G$. The Chow ranks are $(1,6,6,1)$ by
\cite[Cor.~1 and Thm.~9]{NekrasovPanina}.

To compute the Chern numbers, let $z_i=d_i^0+d_i^\infty$ and let $S_r$ be the $r$-th elementary symmetric polynomial in the $z_i$. Since $d_i^0d_i^\infty=0$, we have $z_i^2=t^2$, and the toric Chern class formula \cite[Cor.~11.5]{Danilov} gives
\[
c(T_{U_A/\bT}-\cE)=\dfrac{\prod_{i=1}^6(1+z_i)}{1-t^2}.
\]
Thus the three polynomials in \eqref{eq:chern-application} for
$c_1^3,c_1c_2,c_3$ are
\[
16t^2S_1+6S_3,\ 6t^2S_1+3S_3,\ t^2S_1+S_3.
\]
It remains to compute $\int_{U_A/\bT} t^4S_1$ and $\int_{U_A/\bT} t^2S_3$. Since $z_i+st=(1-s)d_i^0+(1+s)d_i^\infty$,
only maximal cones contribute to the degree of the product below. There are $30$ cones of each type $(|I|,|J|)=(2,3),(3,2)$, since each allowed triple leaves three choices of omitted index. Hence
\[
\int_{U_A/\bT} \sum_{r=1}^6 \prod_{i \neq r}(z_i+st)
=30(1-s)^2(1+s)^3+30(1-s)^3(1+s)^2
=60(1-s^2)^2.
\]
The coefficients of $s^4$ and $s^2$ on the left are
$5 \int_{U_A/\bT}t^4S_1$ and $3 \int_{U_A/\bT}t^2S_3$, so the respective degrees are $12$ and $-40$. With $e=-t^2$ and $|W|=2$, this gives
\[
\int_{W(U_A)/G}(c_1^3,c_1c_2,c_3)=(24,24,14) \text{ with } c_i=c_i(T_{W(U_A)/G}).
\]
\end{example}

\bibliographystyle{amsalpha} 
\bibliography{references}

\end{document}